\documentclass[12pt,reqno]{amsart}
\usepackage[utf8]{inputenc}
\usepackage{amsmath}
\usepackage{amsfonts}
\usepackage{amssymb}
\usepackage{amsthm}
\usepackage{hyperref}
\usepackage{multicol}
\usepackage{pictexwd, dcpic}
\usepackage{fancyhdr}
\usepackage{mathrsfs}
\usepackage{latexsym,mathtools}
\usepackage{bm, enumerate}
\usepackage{graphicx}
\usepackage{color,soul}
\usepackage{xcolor}
\usepackage{hyperref}
\usepackage{dsfont}
\usepackage{todonotes}
\usepackage{tikz-cd}
\makeatletter
\@namedef{subjclassname@2020}{%
	\textup{2020} Mathematics Subject Classification}
\makeatother

\newcommand{\beq}{\begin{eqnarray}}
	\newcommand{\eeq}{\end{eqnarray}}
\newcommand{\beqn}{\begin{eqnarray*}}
	\newcommand{\eeqn}{\end{eqnarray*}}

\reversemarginpar  % These 2 commands work very fine

\numberwithin{equation}{section}

\newtheorem{theorem}{\bf Theorem}[section]
\newtheorem{proposition}[theorem]{\bf Proposition}%[section]
\newtheorem{corollary}[theorem]{\bf Corollary}%[section]
\newtheorem{lemma}[theorem]{\bf Lemma}%[section]
\newtheorem{maintheorem}{Theorem}

\theoremstyle{remark}
\newtheorem{definition}[theorem]{\bf Definition}%[section]
\newtheorem{example}[theorem]{\bf Example}
\newtheorem{Non-example}[theorem]{\bf Non-Example}
\newtheorem{remark}[theorem]{\bf Remark}%[section]

\newcommand{\bydef}{\stackrel{\text{def}}{=}}

\newcommand\T{\mathbb{T}}
\newcommand{\D}{\mathbb{D}}

\newcommand{\C}{\mathbb{C}}

\def\D{\mathbb{D}}

\newcommand{\Ree}{\operatorname{Re}}
\newcommand{\Aut}{\operatorname{Aut}}

\newcommand{\Ran}{\operatorname{Ran}}
\newcommand{\rank}{\operatorname{rank}}
\newcommand{\diag}{\operatorname{diag}}
\newcommand{\id}{\operatorname{id}}

\newcommand{\cD}{\mathcal D}
\newcommand{\UU}{\mathcal U(d)}
\newcommand{\PU}{\operatorname{PU}(d)}
\newcommand{\ip}[2]{\langle #1,#2\rangle}
\newcommand{\norm}[1]{\lVert #1\rVert}

\newcommand{\Om}{\Omega_\nu}
\newcommand{\pe}{\partial_e}
\newcommand{\pS}{\partial_S}
\newcommand{\pdisc}{\partial_{\mathrm{disk}}}
\newcommand{\pf}{\partial_{fb}}
\newcommand{\pExt}{\partial_{\mathrm{Ext}}}
\newcommand{\clOm}{\overline{\Omega}_\nu}
\newcommand{\clpe}{\overline{\partial}_e}
\newcommand{\clpf}{\overline{\partial}_{fb}}
\newcommand{\clpExt}{\overline{\partial}_{\mathrm{Ext}}}
\newcommand{\pt}{p_{_T}}

\theoremstyle{definition}

\theoremstyle{remark}

\hypersetup{
	colorlinks,
	citecolor=blue,
	linkcolor=blue,
	urlcolor=blue}

\begin{document}
\title[The Shilov boundary and the automorphism group]{The Shilov boundary and automorphisms of the numerical radius ball}
\author[Ahmed]{Hamidul Ahmed}
\address[Ahmed]{Department of Mathematics, Indian Institute of Technology Bombay,
Powai, Mumbai, 400076, India}
\email{hamidulahmedslk@gmail.com, 22D0785@iitb.ac.in}

\author[Bhowmik]{Mainak Bhowmik}
\address[Bhowmik]{Department of Mathematics, Indian Institute of Technology Bombay,
Powai, Mumbai, 400076, India}
\email{mainakbhowmik943@gmail.com, mainak@math.iitb.ac.in}

\author[Das]{B. Krishna Das}
\address[Das]{Department of Mathematics, Indian Institute of Technology Bombay,
Powai, Mumbai, 400076, India}
\email{bata436@gmail.com, dasb@math.iitb.ac.in}

\author[Sau]{Haripada Sau}
\address[Sau]{Department of Mathematics, Indian Institute of Science Education and Research, Dr.\ Homi Bhabha Road, Pashan, Pune, Maharashtra 411008, India.}
\email{haripadasau215@gmail.com, hsau@iiserpune.ac.in}

\subjclass[2020]{Primary 32M18, 47A12; Secondary 32A38, 46J10, 32C05, 49J52}
\keywords{Numerical radius unit ball, Shilov boundary,
complex extreme points, extremal numerical contractions,
biholomorphic automorphisms, disk matrices, partial smoothness}

\maketitle

\begin{abstract}
We completely describe of the Shilov boundary and the biholomorphic automorphism group of the numerical radius unit ball
in $M_d(\C)$ for $d\ge 2$.
We identify the complex extreme points with the extremal numerical
contractions and obtain an explicit algebraic criterion for membership
in the Shilov boundary: a numerical contraction $T$ belongs to the Shilov boundary if and only if the polynomial 
\[
\pt(z)=\det(z^2T-2zI_d+T^*)
\]
either vanishes identically or has no zeros in the open unit disk.
We also prove that every biholomorphic automorphism fixes the origin
and is of one of the forms
\[
T\mapsto\omega UTU^*,
\quad
T\mapsto\omega UT^{\mathsf T}U^*,
\]
where $\omega$ is unimodular, $U$ is unitary, and $T^{\mathsf T}$
denotes the transpose of $T$.
Motivated by numerical radius optimization, we apply our analysis
to show that the set of matrices in $M_d(\mathbb C)$ whose numerical ranges are
origin-centred disks has semialgebraic dimension $2d^2-2d$
and contains a relatively open, dense, real-analytic manifold
of the same dimension.

%As an application, we show that the set of matrices whose numerical ranges are origin-centred disks has semialgebraic dimension $2d^2-2d$ and contains a relatively open, dense, real-analytic manifold of the same dimension.

\end{abstract}

\section{Introduction}

While the spectrum of a normal matrix determines it completely up to unitary equivalence, the numerical range of a non-normal matrix reveals much deeper structural and analytic behaviour than its spectrum alone. The fundamental role of the numerical range and numerical radius across operator theory, matrix analysis, and optimization is rooted in the seminal contributions in \cite{Ando, BergerStampfli, DW, Hausdorff, Kippenhahn, Toeplitz}; see also \cite{GustafsonRao} for a systematic account. From an analytic perspective, the numerical range governs the norms of matrix functions, most notably through the spectral-set theorem of Crouzeix and Palencia \cite{CrouzeixPalencia}. From a computational perspective, the numerical radius norm furnishes bounds on matrix powers central to stability analysis and matrix optimization \cite{Crabb-Michigan, Greenbaum-LO, LO}, while Ando's characterization of numerical contractions \cite{Ando} yields a semidefinite representation of the closed unit ball that underpins numerical radius minimization by semidefinite programming. 

This is the second article devoted to the study of the numerical radius unit ball, following the recent work \cite{ABDS-interpolation} on interpolation theory. The previous investigation naturally calls for a deeper understanding of two core aspects of the domain's complex geometry: its Shilov boundary and its group of biholomorphic automorphisms.
 The former identifies the smallest closed subset of the topological boundary on which every function continuous on the closed ball and holomorphic in its interior attains its supremum norm, and is central to the study of inner functions. The latter captures the holomorphic symmetries of the domain and is essential for developing interpolation via a Schur-type algorithm. We determine both objects and relate them to the operator-theoretic structure of numerical contractions.

Throughout the paper, $d\ge2$ is a fixed integer, and
$M_d=M_d(\C)$ denotes the space of complex $d\times d$ matrices.
For $T\in M_d$, its \emph{numerical range} and
\emph{numerical radius} are defined by
\[
W(T)=\{\ip{Tx}{x}:x\in\C^d,\ \norm{x}=1\},
\quad \text{and} \quad
\nu(T)=\max\{|z|:z\in W(T)\}.
\]
The numerical radius is a norm on $M_d$ satisfying
\[
\tfrac12\norm{T}\le\nu(T)\le\norm{T},
\]
where $\norm{T}$ denotes the operator norm. Its open and closed
unit balls are
\[
\Om=\{T\in M_d:\nu(T)<1\},
\quad \text{and} \quad
\clOm=\{T\in M_d:\nu(T)\le1\}.
\]
With $d$ fixed throughout the article, we regard $\Om$ as a
bounded, convex, balanced domain in $M_d\cong\C^{d^2}$. Elements of $\clOm$ are called
\emph{numerical contractions}. A useful description of this
closed ball is
\begin{equation}\label{deltaT}
T\in\clOm
\quad\Longleftrightarrow\quad
\Delta_\omega(T):=I_d-\Ree(\omega T)\succeq 0
\quad\text{for every }\omega\in\T,
\end{equation}
where $\Ree X=(X+X^*)/2$ and $\mathbb T$ is the unit circle.
The positive matrices $\Delta_{\omega}(T)$ are called directional defects, and will connect the geometry of the
ball with positive semidefiniteness and matrix factorization.
Let us consider the uniform algebra
\[
A(\Om) := \{f\in C(\clOm):f|_{\Om}\text{ is holomorphic}\},
\]
equipped with the supremum norm. 
\begin{definition}
The \emph{Shilov boundary} of $\clOm$ with respect to $A(\Om)$
is the smallest closed subset $\pS$ of $\clOm$ such that
\[
\sup_{T\in\clOm}|f(T)|
=
\sup_{T\in\pS}|f(T)|,
\quad f\in A(\Om).
\]
\end{definition}
In the theory of uniform algebras, the notion of a Shilov boundary is attached to the algebra itself, where its existence and uniqueness are guaranteed by general results \cite{Gamelin}. From this viewpoint, 
$\pS$ coincides with the Shilov boundary of $A(\Om)$ via the Gelfand transform. By the maximum modulus principle,
\[
\pS\subseteq\partial\Om
=\{T\in M_d:\nu(T)=1\}.
\]
In several complex variables, the inclusion above can be strict. For instance, the Shilov boundary of the Euclidean unit ball is the entire unit sphere which is its topological boundary, whereas the Shilov boundary of the unit polydisk is the distinguished torus $\mathbb T^n$, a proper subset of its topological boundary \cite{Rudin, RudinPolydiscs}. Further, the operator-norm unit ball in $M_d$ has the unitary group $\mathcal U(d)$ as its Shilov boundary \cite[Example~III.4]{ClercNeeb}. More generally, the Shilov boundary of a bounded symmetric
domain is homogeneous under the action of its automorphism group \cite{ClercNeeb}. For the unit ball of a general finite-dimensional complex Banach space--which need not be symmetric---the Shilov boundary is instead given by the closure of the complex extreme points \cite{Arenson,Choi-Han-Lee}. This interplay between function theory, convexity, and symmetry motivate our operator-theoretic description of the Shilov boundary of $\Om$.

%For example, the Shilov boundary of the polydisc algebra is
%the distinguished torus, whereas that of the Euclidean ball
%algebra is the entire unit sphere; see \cite{RudinPolydiscs,Rudin}.
%The Shilov boundary therefore records which parts of the
%topological boundary are needed to determine the norms of
%holomorphic functions. Its computation is a natural first
%step towards understanding the boundary geometry of $\Om$.

%For finite-dimensional norm balls, this question is closely
%related to complex convexity.
\begin{definition}A point $T\in\clOm$ is
\emph{complex extreme} if for every $H\in M_d$,
\[
T+zH\in\clOm\quad\text{for every }z\in\overline{\D}
\quad\Longrightarrow\quad H=0.
\]
\end{definition}
The notion of complex extremal, introduced by Thorp and Whitley in connection
with the strong maximum modulus principle \cite{TW}, excludes
nonconstant affine complex disks centred at a complex extreme point. We denote
the set of complex extreme points by $\pExt$.
Bishop's boundary theorem \cite{Bishop}, together with the
identification of peak points for finite-dimensional norm-balls
\cite[Proposition~1.1]{Choi-Han-Lee}, gives
\[
\pS=\clpExt.
\]
Thus, the abstract boundary problem reduces to identifying
complex extreme points and understanding their limit points.
Apart from complex extremality, an operator-theoretic notion of extremality arose in the model-theoretic analysis of the numerical radius ball by Dritschel and Woerdeman \cite{DW}.
\begin{definition}\label{def:inner}
A point $T$ in $\clOm$ is called an \emph{extremal numerical contraction} if for every complex Hilbert space $\mathcal K$ and all bounded operators
$B:\mathcal K\to\C^d$ and $C:\mathcal K\to\mathcal K$,
\[
\nu\left(
\begin{pmatrix}
T&B\\
0&C
\end{pmatrix}
\right)\le1
\quad\Longrightarrow\quad B=0.
\]
Here the block operator acts on $\C^d\oplus\mathcal K$.
 
We say that $T$ has the \emph{full basis property} if there exists a basis $\{\varphi_1,\varphi_2,\dots\varphi_d\}$ of $\C^d$ such that 
 \[
|\langle A\varphi_i, \varphi_i\rangle|=\|\varphi_i\|^2, \quad i=1,2,\dots,d.
\]

We denote the sets of extremal numerical contractions, and numerical contractions with full basis property by $\pe$ and $\pf$, respectively.
\end{definition}
Several characterizations of the sets $\pe$ and $\pf$, including one involving the uniqueness of Ando completion, were established by Dritschel and Woerdeman in \cite{DW}. In particular, they showed that $\pf\subseteq \pe $, and every extremal numerical contraction is a norm limit of elements in $\pf$. Taking this as an operator-theoretic starting point for studying the Shilov boundary, our first result identifies extremal numerical contractions with complex extreme points and determines the closure of the resulting class. The bridge between the two notions of extremality is given by the \textit{common defect set}
\[
\cD(T)
:=
\{R\in M_d:0\preceq R\preceq\Delta_\omega(T)
                 \text{ for every }\omega\in\T\}.
\]
A nonzero element in $\cD(T)$ produces both a
nonconstant affine complex disk centred at $T$ and a
nontrivial numerical-contractive extension of $T$.
To describe the limit points of $\partial_e$, we introduce
the {\em normalized disk matrices}: $\mathbb D$ being the open unit disk,
\[
\pdisc
:=
\{T\in M_d:W(T)=\overline{\D}\}
\]
and the polynomial
\[
\pt(z):=\det(z^2T-2zI_d+T^*).
\]
These objects provides the following description of the Shilov boundary $\pS$.

\begin{maintheorem}[Proposition~\ref{prop:defect}, Proposition~\ref{prop:density}, and Theorem~\ref{thm:boundary} below]
\label{main:boundary}
For each $T\in\clOm$,
\[
T\in\pe
\quad\Longleftrightarrow\quad
\cD(T)=\{0\}
\quad\Longleftrightarrow\quad
T\in\pExt.
\]
Every element of $\pdisc$ is a norm limit of extremal
numerical contractions.
Moreover,
\begin{align*}
\pS
=
\clpExt
=\clpe=\clpf &=
\pe\cup\pdisc\\
&
=
\left\{
T\in\clOm:\text{either }
\pt\equiv0
 \text{ or }
\pt(z)\ne0\text{ for every }z\in\D
\right\}.
\end{align*}

\end{maintheorem}

The closure in this theorem is essential: the set $\pe$
need not be closed. The theorem shows that all additional
limit points of $\pe$ are normalized disk matrices, and that every normalized
disk matrix belongs to the Shilov boundary. It also gives
a determinant criterion for Shilov boundary membership, avoiding
the need to construct an approximating sequence of extremals.
%The disk matrices do not exhaust the Shilov boundary: for example, $I_d$ is extremal, but its numerical range is the singleton $\{1\}$.

A key ingredient in our proof is a perturbation result
for rectangular matrix pencils. The factorization of the directional defects as
\[
\Delta_\omega(T)
=(A+\omega B)^*(A+\omega B)
\]
translates the boundary problem into studying the kernels of $A+\omega B$ as $\omega$ varies over $\mathbb T$.
Whenever these kernels span $\C^d$, then $T$ is an extremal numerical contraction.
For normalized disk matrices, the pencil $A+\omega B$ can be chosen rectangular,
and suitable perturbations ensure the required spanning
property---yielding both the key density result at the heart of
Theorem~\ref{main:boundary} and a dimension result presented below.

We now turn to the biholomorphic automorphism group which is a fundamental invariant in the study of complex
domains. It can impose strong restrictions on the domain's geometry
and biholomorphic type \cite{FuIsaevKrantz,IsaevKrantz}.
A classical illustration is the Wong--Rosay theorem: the
existence of an automorphism orbit accumulating at a strongly
pseudoconvex boundary point forces a bounded domain to be
biholomorphic to the unit ball \cite{Rosay, Wong}.
Beyond the strongly pseudoconvex setting, Bedford and
Pinchuk \cite{BedfordPinchuk} classified bounded pseudoconvex
domains in $\C^2$ with real-analytic boundary and noncompact
automorphism group as complex ellipsoids.
These results illustrate the close relationship between
automorphism groups, boundary geometry, and biholomorphic
classification; see also \cite{GreeneKimKrantz} for a
systematic account.

The numerical radius ball has evident linear symmetries:
unimodular multiplication, unitary similarity,
transposition, and their compositions. In fact, Li's classification of linear
numerical-radius preservers \cite[Theorem~1]{Li}
shows that these exhaust its complex-linear
automorphisms. What remains is to determine whether the
domain $\Om$ admits nonlinear biholomorphic automorphisms.
Circularity alone does not rule them out, as the Euclidean
ball demonstrates. We prove that every biholomorphic automorphism of
$\Om$ fixes the origin, whence Cartan's linearity
theorem reduces the problem to the known linear classification.

\begin{maintheorem}[Theorem~\ref{thm:origin} and Theorem~\ref{thm:aut} below]
\label{thm:main-automorphisms}
Every biholomorphic automorphism of $\Om$ fixes the origin
and is one of the following forms
\[
T\mapsto\omega UTU^*,\quad
\
T\mapsto\omega UT^{\mathsf T}U^*,
\]
for some unimidular scalar $\omega$ and a unitary matrix $U$, where $T^{\mathsf T}$ is the transpose of $T$.

Within either form, $\omega$ is unique and
$U$ is unique up to multiplication by a scalar unitary.
\end{maintheorem}

Let $\Aut(\Om)$ denote the group of biholomorphic automorphisms of $\Om$. The main contribution here is ruling out the nonlinear automorphisms. The proof uses the description of the orbit of the origin due to Kaup and Upmeier
\cite{KU}, along with Cartan's uniqueness and linearity
theorems \cite{Rudin}. Specifically, certain two-dimensional linear
sections of $\Om$ are biholomorphic to the unit ball of
$\ell^1_2$, namely
\[
\mathcal B=\{(z,w)\in\C^2:|z|+|w|<1\},
\]
whose biholomorphic automorphisms fix the origin. 
The rigidity of $\mathcal B$ constrains the $\Aut(\Om)$-orbit
of the origin and ultimately forces it to be singleton.

The complete description of $\Aut(\Om)$ has several geometric and algebraic consequences.
Since the origin is the unique common fixed point of $\Aut(\Om)$, the ball $\Om$ is inhomogeneous.
More strongly, $\Om$ is not biholomorphic to any Reinhardt
domain. We also show that every biholomorphism from $\Om$
onto a bounded circular domain containing zero is linear.
Since the members of $\Aut(\Om)$ extend to $\clOm$, they
preserve its Shilov boundary, its extremal points, and its
normalized disk matrices. Their action rotates numerical ranges and
the zeros of $\pt$, providing concrete invariants of
boundary orbits. Finally, the identification of the maximal
ideal space of $A(\Om)$ with $\clOm$ yields an explicit
description of all complex algebra automorphisms of
$A(\Om)$ as composition operators induced by
elements of $\Aut(\Om)$. 
%automorphisms of $\Om$. %Theorem~\ref{thm:main-automorphisms}.

Our boundary analysis also finds an application in numerical radius optimization, with connections to matrix approximation and feedback control \cite{AksoyLewicki,LO}. Through the positivity characterizations
of Ando and Mathias \cite{Ando,Mathias} such problems can be formulated via semidefinite programming, and their solutions often generate matrices whose numerical ranges are disks centred at zero. Describing the dimension and smooth structure of the set of disk matrices thus sheds light on the geometry of optimal solutions.

Recently, Lewis and Overton have provided sufficient conditions on matrices in $M_d$ around which the set of normalized disk matrices $\pdisc$ and the set of {\em disk matrices},
$$
\mathscr D_d :=\{T\in M_d:W(T)=r\overline{\D} \text{ for some }r\ge0\}
$$
are locally analytic manifolds of codimension $2d+1$ and $2d$, respectively; see \cite[Theorem~6.4 and Theorem~7.4]{LO}. To analyze the variational behavior of the non-smooth numerical radius norm on $M_d$, they established its partial smoothness---a notion introduced by Lewis \cite{LewisActive} describing functions that vary smoothly along a manifold while behaving sharply in all normal directions---at the matrices satisfying their hypothetical condition relative to the local manifold structure of 
$\mathscr D_d$. In $d=3$ case, they showed that $\mathscr D_3$ is the closure of a $12$-dimensional manifold \cite[Theorem~9.2 and Corollary~9.9]{LO}.
Here we introduce the subsets
\[
\mathcal G_d:=
\left\{
T\in\pdisc:
\begin{array}{l}
\dim\ker\Delta_\omega(T)=1
       \text{ for every }\omega\in\T,\\[2pt]
\displaystyle
\operatorname*{span}_{\omega\in\T}
       \ker\Delta_\omega(T)=\C^d
\end{array}
\right\},
\]
and 
\[
\mathscr G_d := \{rT \in M_d:r>0,\ T\in\mathcal G_d\}.
\]
Combining our density argument with the local manifold results of Lewis and Overton, we prove that $\mathcal G_d$ and $\mathscr G_d$ are relatively open, dense real-anlytic submanifolds of $\pdisc$ and $\mathscr D_d$, respectively. As a consequence, we determine the semialgebraic dimensions of $\pdisc$ and $\mathscr D_d$ to be $2d^2-2d-1$ and $2d^2-2d$, respectively, for any $d\ge 2$, extending Lewis-Overton's $3\times 3$ picture to arbitrary dimension. Specifically, we establish the following theorem.
\begin{maintheorem}[Theorem~\ref{thm:disk-geometry} below]
\label{thm:main-disk-geometry}
The sets $\mathcal G_d\subseteq\pe$ and $\mathscr G_d$
are relatively open dense real-analytic submanifolds
of $\pdisc$ and $\mathscr D_d$,
respectively, with
\[
\dim_{\mathbb R}\mathcal G_d
=\dim_{\mathbb R}\pdisc
=2d^2-2d-1,
\quad
\dim_{\mathbb R}\mathscr G_d
=\dim_{\mathbb R}\mathscr D_d
=2d^2-2d,
\]
where the dimensions of the ambient sets are understood
in the semialgebraic sense.

Moreover, the numerical radius is real analytic on
$\mathscr G_d$ and partly smooth at each of its points
relative to $\mathscr G_d$.
\end{maintheorem}

The proof combines a strengthened form of our density result (see Proposition~\ref{prop:density}) with the local manifold theorems of Lewis and Overton. The link is a polynomial kernel vector obtained from certain
minors and its coefficient vectors which form a basis, thereby
verifying the hypotheses of the local manifold theorems of Lewis and Overton.
Density then determines the dimensions of the entire semialgebraic sets.
These dimensions count the local
degrees of freedom in the disk-matrix class, while partial
smoothness of the numerical radius norm separates its smooth tangential behaviour from its 
nonsmooth transverse behaviour---relevant to the stability analysis
and identification of solutions in nonsmooth optimization \cite{LewisActive}. Thus, our approximation
argument that identifies part of the Shilov boundary of $\Om$,
also clarifies the geometry of a class of matrices arising
naturally in numerical radius optimization.

The paper is organized as follows. In Section~\ref{Sec:Extremality}, we compare the notions of extremality
and develop the defect and factorization criteria. Section~\ref{sec:Shilov} identifies the Shilov boundary
using a key approximation result. Section~\ref{sec:automorphisms} classifies the biholomorphic
automorphisms of $\Om$, and Section~\ref{sec:consequences} explores the geometric and
algebraic consequences of this classification. 
Finally, Section~\ref{sec:application} determines the semialgebraic dimension of the set of disk matrices, connecting our boundary analysis to the study of partial smoothness of the numerical radius norm.

\section{Notions of extremality and their relationships} \label{Sec:Extremality}

The numerical radius unit ball carries several notions of extremality, arising from its convex geometry, complex structure, and operator-theoretic properties. The operator-theoretic notion of extremality originates from Agler's abstract model theory, which characterizes a family of operators via a distinguished subclass whose restrictions to invariant subspaces recover the entire family \cite{Agler}. This framework was studied for numerical contractions by Dritschel and Woerdeman~\cite{DW}, and later extended to the broader class of $\rho$-contractions by Dritschel, McCullough, and Woerdeman~\cite{DMW}.

In this section, we study various notions of extremality. We show first that the set of extremal numerical contractions $\pe$ coincides with the set of of complex extreme points $\pExt$. This equivalence connects the operator-theoretic and complex-geometric descriptions of extremality and will be useful in the study of
the Shilov boundary in the subsequent section.
For the proof let us recall that $T\in \clOm$ is equivalent to
\[
\Delta_\omega(T)=I_d-\Ree(\omega T)\succeq0
\quad\text{for every }\omega\in\T.
\]
We call $\Delta_{\omega}(T)$ a \textit{directional defect} of $T$. Also, for
$T\in\clOm$, recall the common defect set
\begin{equation}\label{RT}
\cD(T)=
\{R\in M_d:0\preceq R\preceq\Delta_\omega(T)
\text{ for every }\omega\in\T\}.
\end{equation}
We shall see that a nonzero element
of $\cD(T)$ gives rise both to a nonconstant affine complex disk centered at $T$
contained in $\overline{\Omega}_\nu$, and to a nontrivial
extension of $T$ that is a numerical contraction. This observation
 naturally connects the two notions of extremality. Several characterizations of extremal numerical contractions obtained in ~\cite{DW} including one in terms of the uniqueness of the Ando completion; see \cite[Theorem~2.19]{DW}. The following result provides further criteria that complement those characterizations.
\begin{proposition}\label{prop:defect}
  Let $T$ be in $\clOm$. Then the following are equivalent:
    \begin{enumerate}
        \item[\textup{(i)}] $T\in \pe$;
        \item[\textup{(ii)}]  $T\in \pExt$;
        \item[\textup{(iii)}] $\cD(T)=\{0\}$.     
        \end{enumerate}
        
        In particular, every extremal numerical contraction has numerical radius $1$.
\end{proposition}
\begin{proof} $(i) \Rightarrow (ii)$
Suppose that $T$ is an extremal numerical contraction and $H\in M_d$ be such that
\[
\nu(T+zH)\le1,\quad z\in\overline{\D}.
\]
We claim that
\[
\widehat T=
\begin{pmatrix}
T&H\\
0&T
\end{pmatrix}
\]
is a numerical contraction.

For $x,y\in\C^d$, put
$f_\theta=e^{i\theta}x+y$. Orthogonality of the
exponentials gives
\[
\left\langle
\widehat T\binom{x}{y},\binom{x}{y}
\right\rangle
=
\frac1{2\pi}\int_0^{2\pi}
\left\langle
(T+e^{i\theta}H)f_\theta,f_\theta
\right\rangle\,d\theta.
\]
Consequently,
\[
\begin{aligned}
\left|
\left\langle
\widehat T\binom{x}{y},\binom{x}{y}
\right\rangle
\right|
&\le
\frac1{2\pi}\int_0^{2\pi}\|f_\theta\|^2\,d\theta 
=\|x\|^2+\|y\|^2.
\end{aligned}
\]
Thus $\nu(\widehat T)\le1$. Since $T$ is extremal,
the off-diagonal block $H$ must vanish.
Therefore $T$ is complex extreme.

$(ii) \Rightarrow (iii)$ Suppose $T$ is complex extreme and $0\neq R\in \cD(T)$. Then for any $|z|\le1$,
$$
 \Delta_\omega(T+zR) =\Delta_\omega(T)-\operatorname{Re}(\omega z)R \succeq\Delta_\omega(T)-R\succeq0.
 $$
Since $T$ is complex extreme, $R$ must be zero. Therefore, $\cD(T)=\{0\}$.

$(iii) \Rightarrow (i)$ Suppose $\cD(T)=\{0\}$ and there exist a Hilbert
space $\mathcal K$ and bounded operators
$B:\mathcal K\to\C^d$ and $C:\mathcal K\to\mathcal K$ such that
\[
\nu\left(\widehat T=
\begin{pmatrix}
T&B\\
0&C
\end{pmatrix}
\right)\le1.
\]
Then compressing $\widehat T$ to $\mathcal K$ we get that \(\nu(C)\le1\). Since $\widehat T$ is a numerical contraction, for every \(\omega\in\T\), 
\begin{equation}\label{eq:coextension-positive}
\Delta_{\omega}(\widehat T)=I_{2d}-\Ree(\omega \widehat T)= \begin{pmatrix}
  \Delta_\omega(T)& -\frac\omega 2 B \\
  -\frac{\overline\omega}{2} B^* & \Delta_\omega(C)
 \end{pmatrix}\succeq0.
\end{equation}
Consequently, by the Cauchy-Schwarz inequality for the positive semidefinite sesquilinear form associated with $\Delta_{\omega}(\widehat T)$, we get 
$$
 \frac14|\langle By,x\rangle|^2
 \le\langle\Delta_\omega(T)x,x\rangle \langle\Delta_\omega(C)y,y\rangle\le 2  \langle\Delta_\omega(T)x,x\rangle    \|y\|^2,\quad x\in \mathbb C^d, y\in\mathcal K,
$$
where for the last inequality we use that \(0\preceq\Delta_\omega(C)\preceq2I\), for any $\omega \in \T$.
Taking the supremum over unit vectors $y\in\mathcal K$ yields
\[
\frac18\|B^*x\|^2\le \langle\Delta_\omega(T)x,x\rangle,\quad x\in \C^d,
\]
and therefore,
\[
0\preceq \frac 18 BB^*\preceq\Delta_\omega(T),\quad \omega\in\mathbb T.
\]
Since $\cD(T)=\{0\}$, $B$ must be zero, which shows that $T$ is an extremal numerical contraction. 

For the last assertion, we note that the complex extreme points cannot be an interior point of $\Om$.
This completes the proof. 
\end{proof}

Every uniform algebra on a compact Hausdorff space has a Shilov
boundary; see \cite{Gamelin}. When the underlying space is
metrizable, by Bishop's minimal boundary theorem
\cite[Theorem~1]{Bishop} the peak points of $A(\Om)$
form its smallest boundary, which need not be closed.
Their closure is therefore the Shilov boundary.
%Bishop's minimal boundary theorem identifies the
%Shilov boundary with the closure of the set of peak points
%\cite[Theorem~1]{Bishop}. 
Recall that a point $T\in\clOm$ is
a \emph{peak point} for $A(\Om)$ if there exists $f\in A(\Om)$
such that $f(T)=1$ and
\[
|f(S)|<1
\quad\text{for every }S\in\clOm\setminus\{T\}.
\]
For the algebra of functions continuous on the closed unit ball
of a finite-dimensional complex Banach space and holomorphic
in its interior, the peak points are precisely the complex
extreme points \cite[Proposition~1.1]{Choi-Han-Lee}.
Consequently, the Shilov boundary of $A(\Om)$ is the closure
of $\pExt$. By \cite[Proposition 2,2]{DW}, $\pf\subseteq\pe$ and every element of $\pe$ can be approximated by elements in $\pf$; see the implication $(1)\Rightarrow (4)$ in \cite[Theorem~2.19]{DW}. Combining these facts with the preceding result
gives the following description of the Shilov boundary.
\begin{theorem}\label{thm:shilov-closure}
The peak points of $A(\Om)$ are exactly $\pe$, and the Shilov boundary $\pS$ of $\clOm$ is given by
\begin{equation}\label{eq:shilov-closure}
 \pS=\clpExt=\clpe=\clpf.
\end{equation}
\end{theorem}

Thus, to understand $\partial_S$, we need to characterize the closure of $\partial_e$. We begin with an example showing that $\partial_e$ need not be closed.
\begin{example}\label{exp:nonclosed}
For $0<t<1$, define a family of $3 \times 3$ matrices:
\[
 T_t \bydef \begin{pmatrix}
 0&2\sqrt{1-t^2}&0\\0&0&2t\\0&0&0
 \end{pmatrix}
\]
in $\overline{\Omega}_\nu$.
 For each $\omega \in \T$, the unit vector
\[
 x_\omega=\frac{1}{\sqrt{2}}(\sqrt{1-t^2}\,\omega,\ 1,\ t\bar\omega) \in \C^3\ \text{ satisfies }\ |\langle T_t x_\omega, x_\omega \rangle| =1.
\]
 Moreover, for any three distinct uni-modular constants $\omega_1, \omega_2, \omega_3$, the vectors $\{x_{\omega_j}: j=1, 2, 3\}$ form a basis of $\C^3$. Hence, $T_t$ has full basis property, and by Proposition~2.2 of \cite{DW}, $T_t\in \pf\subseteq \pe$ for every $t$.
Let $E_{ij}$ denote the $3 \times 3$ matrix with $1$ as $(i, j)$ entry and zero elsewhere.
Clearly, 
$$ 
T_t \to T_0 = 2E_{12} \text{ as } t\to 0^+
$$
and check that for every $z\in \overline{\D}$
\[
 \nu(T_0 + z E_{33}) =1.
 \]
 Thus, $T_0$ is not in $\partial_{\operatorname{Ext}}=\partial_e$ although $T_0\in\mathcal \partial_S=\overline{\partial}_{fb}$.
\end{example}
\begin{remark}
%\leavevmode
%\begin{enumerate}
%\item[(i)] 
(i) Example~\ref{exp:nonclosed} demonstrates that the implication $(4)\Rightarrow(1)$ in \cite[Theorem~2.19]{DW} does not hold in general, i.e., a norm limit $T\in\clOm$ of elements in $\pf$ need not be an extremal numerical contraction. 
Specifically, the approximating matrices in Example~\ref{exp:nonclosed} possess the full basis property, whereas their limit fails to be an extremal numerical contraction. While this does not affect the forward approximation assertion $(1)\Rightarrow(4)$, it indicates that the converse does not hold without additional hypotheses. Consequently, what we have is
\[
 \clpf \nsubseteq \pe.
\]
%Thus $\partial_e$ need not be closed, even in a fixed finite dimension.

%\item[(ii)] 
(ii) Example~\ref{exp:nonclosed} also shows that the implication $(4)\Rightarrow(5)$ in \cite[Theorem~2.19]{DW} fails in general, i.e., a norm limit $T\in\clOm$ of elements in $\pf$ need not have a unique Ando completion (equivalently, its minimal and maximal Ando completions need not coincide). Indeed, for the limiting matrix $T_0$ in Example~\ref{exp:nonclosed}, every matrix of the form
\[
Z_s=\operatorname{diag}(1,-1,s),\quad -1\le s\le 1,
\]
is an Ando completion of $T_0$, since
\[
\begin{pmatrix}
I_3+Z_s&T_0\\
T_0^*&I_3-Z_s
\end{pmatrix}\succeq 0.
\]
After a simultaneous permutation of rows and columns, this block matrix becomes
\[
\begin{pmatrix}
2 & 2\\
2 & 2
\end{pmatrix}
\oplus \operatorname{diag}(0,0,1+s,1-s)\succeq 0.
\]
Hence $T_0$ satisfies condition~$(4)$ while admitting infinitely many Ando completions, so condition~$(5)$ fails.
%\end{enumerate}
\end{remark}

We end the section with a characterization of $\pf$ and a sufficient determinant criteria for extremal numerical contractions, which we use. 
For $T\in \overline{\Omega}_\nu$, the directional defect 
\[\Delta_\omega(T)=I_d-\frac \omega 2 T+\frac{\overline\omega}{2} T^*\]
is a nonnegative matrix-valued Laurent polynomial in $\omega$ of degree at most one. The operator Fej\'er--Riesz theorem \cite[Theorem~2.1]{DR} gives matrices $A, B\in M_d$ such that
\begin{align} \label{eq:F-R-factor-1}
    \Delta_\omega(T) = (A+ \omega B)^*(A + \omega B), \quad \omega\in\mathbb T. 
\end{align}
Moreover, the matrix valued polynomial $A+zB$ is outer in the sense that the associated multiplication operator
\[
 M_{A+zB}:H^2(\D,\C^d)\to H^2(\D,\C^d), \quad f\mapsto (A+zB)f 
\]
satisfies 
\begin{equation}\label{eq:closed range}
\overline{\Ran} M_{A+zB}=H^2(\D,\mathcal M)
\end{equation}
for some non-zero subspace $\mathcal M\subseteq \mathbb C^d$. Applying $M_{A+zB}$ to constant functions shows that both $\Ran A$ and $\Ran B$ are subspaces of $\mathcal M$.
In fact, since the evaluation at a point $z_0\in\D$ is continuous, it follows from ~\eqref{eq:closed range} that $\Ran (A+z_0B)=\mathcal M$ for any $z_0\in\D$. 
If $\dim \mathcal M =m$, consider a partial isometry $U: \C^d \to \C^m$ with initial space $\mathcal M$ and target space $\C^m$. 
%which sends an orthonormal basis of $\mathcal M$ to $\C^m$ and $\mathcal M^ \perp$ to $0$. 
Since $U^*Uh = h$ for all $h\in \mathcal M$, and $\Ran A, \Ran B\subseteq \mathcal M$, the factorization in ~\eqref{eq:F-R-factor-1} remains unchanged even if we replace $A,B$ by $UA$ and $UB$, respectively. Thus, we obtain the following factorization result, which we record for later use. 
\begin{proposition}\label{prop:factor}
For every $T\in\clOm$ there exist an integer $1\le m\le d$ and
matrices $A,B\in M_{m,d}(\C)$ such that for all $\omega\in\T$,
\begin{equation}\label{eq:factor}
 \Delta_\omega(T)=(A+\omega B)^*(A+\omega B)\  \text{ or,  equivalently }
A^*A + B^*B = I_d \text{ and } T=-2B^*A. 
 %\quad \omega\in\T.
\end{equation}
%\begin{equation}\label{eq:coeff}
 %A^*A+B^*B=I_d,\quad T=-2A^*B.
%\end{equation}
The multiplication operator
\[
 M_{A+zB}:H^2(\D,\C^d)\to H^2(\D,\C^m)
\]
has a dense range. Consequently, $\rank(A+zB)=m$ for every $z\in\D$,
and in particular $\rank A=m$.
\end{proposition}
We are now ready to characterize $\pf$ by a spanning condition on kernels and to give a sufficient condition for extremality in terms of a determinant.
%condition on the outer factors of the defect $\Delta_\omega(T)$ so that $T$ becomes an extremal numerical radius contraction.

\begin{proposition}
\label{prop:zerofree}
Let $T\in\clOm$, and let $A,B\in M_{m,d}(\C)$ be as in
Proposition~\ref{prop:factor}, so that
\[
\Delta_\omega(T)=(A+\omega B)^*(A+\omega B)
\quad (\omega\in\T).
\]
Define
\[
\pt(z)=\det(z^2T-2zI_d+T^*), \quad z\in\C.
\]
\begin{enumerate}
\setlength{\itemsep}{8pt}
\item[\textup{(a)}] The following are equivalent:
\begin{enumerate}
\setlength{\itemsep}{5pt}
\item[\textup{(1)}] $T\in\pf$;
\item[\textup{(2)}] $\displaystyle
\operatorname*{span}_{\omega\in\T}
\ker\Delta_\omega(T)=\C^d$;
\item[\textup{(3)}] $\displaystyle
\operatorname*{span}_{\omega\in\T}
\ker(A+\omega B)=\C^d$.
\end{enumerate}
Moreover, each of these conditions implies that $T\in\pe$.

\item[\textup{(b)}] If $\pt$ is not identically zero, then
\[
T\in\pe
\ \text{ if and only if }\
\pt(z)\ne0 \text{ for every }z\in\D.
\]
\end{enumerate}
\end{proposition}

\begin{proof}
For a unit vector $x$ and $\omega\in\T$, positivity of
$\Delta_\omega(T)$ gives
\[
 x\in\ker\Delta_\omega(T)
 \quad\Longleftrightarrow\quad
 \Ree\bigl(\omega\langle Tx,x\rangle\bigr)=1
 \quad\Longleftrightarrow\quad
 \langle Tx,x\rangle=\overline\omega.
\]
The last equivalence uses $|\langle Tx,x\rangle|\le1$.
Thus $|\langle Tx, x\rangle|=1$ for a unit vector $x$ if and only if $x\in \ker \Delta_{\omega}(T)$ for some $\omega\in \mathbb T$. 
%the unit vectors at which the numerical radius is attained are
%exactly the unit vectors in the union of the kernels
%$\ker\Delta_\omega(T)$. 
This proves the equivalence of (1) and (2).
The equivalence of (2) and (3) follows from
\[
\ker\bigl(F(\omega)^*F(\omega)\bigr)
=\ker F(\omega),
\quad F(\omega)=A+\omega B.
\]
For the moreover part, suppose that (2) holds and $R\in\cD(T)$.
If $x\in\ker\Delta_\omega(T)$, then
\[
 0\le\langle Rx,x\rangle
 \le\langle\Delta_\omega(T)x,x\rangle=0.
\]
Hence $R^{1/2}$ vanishes on every such kernel, and the spanning
condition gives $R=0$. Then by Proposition~\ref{prop:defect}, $T\in\pe$.

To prove~(b), suppose $\pt\not\equiv0$. 
%and choose the outer
%factorization from Proposition~\ref{prop:factor}, with
%$A,B\in M_{m,d}(\C)$ and $m\le d$. 
If $m<d$, then
$F(\omega)=A+\omega B$ has a nontrivial kernel for every
$\omega\in\T$, so $\Delta_\omega(T)$ is singular for every
$\omega\in\T$. Then the identity 
\begin{equation}\label{eq:p-on-circle}
\omega^2T-2\omega I_d+T^* = -2 \omega \Delta_\omega(T),\quad \omega\in\mathbb T
\end{equation}
would imply
$\pt\equiv0$, a contradiction. Hence $m=d$.
Consequently, for each $z\in\D$, $A+zB$ is invertible. In particular, $A$ is invertible.

Set
\[
C:=A^{-1}B,\quad F(z):=A+zB=A(I_d+zC), \quad z\in\D.
\]
The invertibility of $F$ on $\D$ implies
$\sigma(C)\subseteq\overline{\D}$. Indeed, an eigenvalue
$\lambda$ with $|\lambda|>1$ would make
$F(-1/\lambda)$ singular with $-1/\lambda\in\D$.
Using \eqref{eq:factor}, we obtain
\begin{equation}\label{eq:polynomial-factor}
z^2T-2zI_d+T^*
=-2(zA^*+B^*)(A+zB)
=-2(zI_d+C^*)A^*F(z).
\end{equation}
Since $A^*F(z)$ is invertible on $\D$, this gives
\[
\pt(z)\ne0\quad\text{for every }z\in\D
\quad\Longleftrightarrow\quad
\sigma(C)\subseteq\T.
\]
Thus, it remains to show that $T\in\pe$ if and only if
$\sigma(C)\subseteq\T$.

Suppose first that $C$ has an eigenvalue $\lambda$ with
$|\lambda|<1$ and an associated eigenvector $x\neq 0$. Let $\alpha>0$ be the smallest eigenvalue of $A^* A$.
Then for any $\omega\in \mathbb T$,
\begin{align*}
(1-|\lambda|)^2\alpha\|x\|^2 &\le |1+\omega\lambda|^2\alpha\|x\|^2\\
&\le \alpha\langle (1+\omega\lambda)x, (1+\omega\lambda)x\rangle\\
%&\le \alpha^2\langle (I+\omega C)^* (I+\omega C)x, x\rangle\\
&\le \langle (I+\omega C)^*A^*A (I+\omega C)x, x\rangle\\
&= \langle F(\omega)^*F(\omega)x, x\rangle.
\end{align*}
This shows that $0\neq (1-|\lambda|)^2\alpha^2 P_{\C x}\in \cD(T)$, where $P_{\C x}$ is the orthogonal projection on the one dimensional space $\C x$, and therefore $T\notin\pe$.   
%Choose $x\ne0$ satisfying
%$C^*x=\overline{\lambda}x$. For every $y\in\C^d$ and
%$\omega\in\T$,
%\[
%x^*A^{-1}F(\omega)y
%=x^*(I_d+\omega C)y
%=(1+\omega\lambda)x^*y.
%\]
%Consequently,
%\[
%|x^*y|
%\le M\norm{F(\omega)y},
%\quad
%M:=\frac{\norm{x^*A^{-1}}}{1-|\lambda|}>0.
%\]
%Squaring this inequality yields
%\[
%0\ne M^{-2}xx^*
%\le F(\omega)^*F(\omega)
%=\Delta_\omega(T)
%\quad(\omega\in\T).
%\]
%Thus $\cD(T)\ne\{0\}$ and $T\notin\pe$.

Conversely, suppose that $\sigma(C)\subseteq\T$.
Let $R\in\cD(T)$ and set $L=R^{1/2}$. Since
\[
R\preceq F(\omega)^*F(\omega)
\quad(\omega\in\T),
\]
we have
\begin{equation}\label{eq:chain-estimate}
\|Ly\|\le\|F(\omega)y\|
=\|A(C+\overline{\omega}I_d)y\|
\quad(y\in\C^d,\ \omega\in\T).
\end{equation}
We show that $L$ annihilates every generalized eigenvector
of $C$. Fix $\lambda\in\sigma(C)$ and put
$N=C-\lambda I_d$. We prove by induction on $k\ge1$ that
\[
Lv=0 \ \text{whenever } N^kv=0.
\]
For $k=1$, taking $\omega=-\overline{\lambda}$ and $y=v$
in \eqref{eq:chain-estimate} gives $Lv=0$.
Suppose the assertion holds for $k-1$, and let $N^kv=0$.
For $\omega\in\T$, set
\[
q=\lambda+\overline{\omega},
\quad
y_\omega=\sum_{j=0}^{k-1}(-q)^jN^{k-1-j}v.
\]
Since $N^kv=0$, we have
\begin{align*}
(C+\overline{\omega}I_d)y_\omega  =(N+qI_d)y_\omega
&=\sum_{j=0}^{k-1}(-q)^jN^{k-j}v
  +\sum_{j=0}^{k-1}q(-q)^jN^{k-1-j}v\\
&=\sum_{j=0}^{k-1}(-q)^jN^{k-j}v
  -\sum_{j=1}^{k}(-q)^jN^{k-j}v\\
&=N^kv-(-q)^kv
=(-1)^{k-1}q^kv.
\end{align*}
%\[
%(C+\overline{\omega}I_d)y_\omega
%=(N+qI_d)y_\omega
%=(-1)^{k-1}q^kv.
%\]
Every term $N^{k-1-j}v$ with $j<k-1$ belongs to
$\ker N^{k-1}$, so the induction hypothesis yields
\[
Ly_\omega=(-q)^{k-1}Lv.
\]
Thus \eqref{eq:chain-estimate} and the above identities imply
\[
|q|^{k-1}\|Lv\|= \|L y_{\omega}\|\le \|A(C+\overline{\omega}I_d)y_{\omega}\|\le |q|^k\|Av\|.
\]
Dividing by $|q|^{k-1}$ when $q\ne0$ and letting
$\omega\to-\overline{\lambda}$ along $\T$, we obtain
$Lv=0$.
Since the generalized eigenspaces of $C$ span $\C^d$, $L=0$, and hence $R=0$, proving that $T\in\pe$. This completes the proof.
\end{proof}

\section{The Shilov boundary and a determinant criterion}\label{sec:Shilov}
The identification of complex extreme points with extremal numerical
contractions gives
\[
\partial_S=\clpe.
\]
Example~\ref{exp:nonclosed} in the preceding section shows that $\partial_e$ need
not be closed. Thus determining the Shilov boundary requires
understanding limit points of extremal numerical contractions that are
not extremal. In that example, the limiting matrix has the
entire closed unit disk as its numerical range, motivating us to introduce
the class of normalized disk matrices
\[
\pdisc
=
\{T\in M_d:W(T)=\overline{\mathbb D}\}.
\]
In this section, we investigate the role of $\pdisc$ in describing
$\clpe$ and derive a determinant criterion for membership in
$\partial_S$. This criterion provides a concrete way to recognize
points of the Shilov boundary without constructing an approximating
sequence of extremal numerical contractions.
%and connects the function-theoretic definition of the Shilov boundary
%with the matrix structure of numerical contractions.
%Towards that we define a polynomial $p_T$ associated to a matrix $T$ in $M_d$ as
%$$
%p_T(z) \bydef \det(z^2 T -2 z I_d + T^*).
%$$
%In the subsequent discussions the matrices in $M_d$ having $\overline{\D}$ as their numerical ranges is quite important. Let $$\partial_f \bydef  \{T \in M_d: W(T) = \overline \D \},$$ where $W(T)$ is the numerical range of $T$. 
The following algebraic description of $\pdisc$ is due to Lewis and Overton \cite[Proposition~6.1]{LO} (see also \cite[Theorem~4.5]{Poon}) complementing the characterizations obtained in \cite{Crouz, DW}. We record a simple proof here.
\begin{proposition}\label{prop:disk}
For $T\in\clOm$, the following are equivalent:
\begin{itemize}
\item[(i)] $T\in\pdisc$;
\item[(ii)]
$\det\Delta_\omega(T)=0$ for every $\omega\in\T $;
 \item[(iii)] $\pt(z) = \det(z^2 T -2 z I_d + T^*)=0$ for all $z\in\mathbb D$.
\end{itemize}
\end{proposition}
\begin{proof}
For every unit vector $x\in\C^d$ and every $\omega\in\T$,
\[
\Delta_\omega(T)x=0
\Longleftrightarrow
\ip{\Delta_\omega(T)x}{x}=0
\Longleftrightarrow
\Ree\bigl(\omega\ip{Tx}{x}\bigr)=1
\Longleftrightarrow
\ip{Tx}{x}=\overline{\omega}.
\]
The first equivalence follows from the positivity of
$\Delta_\omega(T)$, and the last uses
$|\ip{Tx}{x}|\le1$.
Thus $\Delta_\omega(T)$ has a nontrivial kernel for every
$\omega\in\T$ if and only if $\T\subseteq W(T)$.
Since $W(T)\subseteq\overline{\D}$ and $W(T)$ is convex
by the Toeplitz--Hausdorff theorem, this is equivalent
to $W(T)=\overline{\D}$; see \cite[Chapter~1]{HJ}.
This proves the equivalence of \textup{(i)} and \textup{(ii)}.

The equivalence of \textup{(ii)} and \textup{(iii)} follows from the following operator identity:
\begin{equation*}\label{eq:determining-poly}
\omega^2T-2\omega I_d+T^*
=-2\omega\Delta_\omega(T),
\quad \omega\in\T,
\end{equation*}
and an application of the Identity theorem.
This completes the proof.
\end{proof}
\begin{remark}\label{lessrank}
For $T\in\pdisc$, consider the outer factorization of $\Delta_\omega(T)$, as in Proposition~\ref{prop:factor},
\[
\Delta_\omega(T)
=(A+\omega B)^*(A+\omega B),
\quad \omega\in\T,
\]
where $A,B\in M_{m,d}(\C)$ and $m\le d$. Then we must have
$m<d$. Indeed, if $m=d$, then by the result above,
\[
0=\det\Delta_\omega(T)=|\det(A+\omega B)|^2
\quad(\omega\in\T).
\]
Thus the polynomial $\det(A+zB)$ vanishes identically,
contradicting the full row rank of the outer factor
$A+zB$ on $\D$.
\end{remark}
For $T\in \pdisc$, the rectangular structure in its outer factorization implies that each boundary
pencil $A+\omega B$ has a nontrivial kernel. However, in general, 
kernels of $A+\omega B$ may not span $\C^d$, and therefore $T$ need not be an element of $\pf$, in general.
%so we can not conclude that $T$ is exapply part~(a) of
%Proposition~\ref{prop:zerofree} to
%establish the extremality of $T$.
The following perturbation lemma provides a way to approximate the original pencil by a sequence of boundary pencils $A+\omega B_k$ with full row rank whose kernels span $\C^d$. The perturbed pencils will then produce numerical contractions with full basis property close to $T$.
\begin{lemma}\label{lem:pencil}
Let $1\le m<d$, and let $A,B\in M_{m,d}(\C)$ with
$\operatorname{rank}A=m$. There exist matrices $B_k\to B$
such that
\[
\operatorname{rank}(A+zB_k)=m,
\quad z\in\C,
\]
and
\[
\operatorname*{span}_{\omega\in\T}
\ker(A+\omega B_k)=\C^d.
\]
\end{lemma}
\begin{proof}
Since $\rank A=m$, choose $x_1,\ldots,x_m\in \mathbb C^d$ such that $Ax_j=e_j$, where $e_j$'s are the standard orthonormal basis of $\C^m$.  If
$y_1,\ldots,y_{d-m}$ is a basis of $\ker A$, then the matrix
\[S=[x_1,\ldots,x_m,y_1,\ldots,y_{d-m}]\in M_d\]
is invertible, as its columns are linearly independent. Also, observe that 
\[
AS=(I_m\ \ 0),\quad BS=(C\ \ D),
\]
where $C\in M_m$ and $D\in M_{m,d-m}(\C)$.
 Since
\[
\ker\bigl((A+\omega B)S\bigr)
=S^{-1}\ker(A+\omega B), \quad \omega\in \mathbb T,
\]
and 
\[
\rank (A+zB)=\rank (A+zB)S, \quad z\in\D,
\]
it suffices to prove the result after replacing $(A,B)$
by $(AS,BS)$. Thus, we assume
\[
A=(I_m\ \ 0),\quad B=(C\ \ D),
\]
where $C\in M_m$ and $D\in M_{m,d-m}(\C)$. Let $b$ be the first column of $D$. The function
\[
P(C,b):=\det[b,Cb,\ldots,C^{m-1}b]
\]
is a polynomial in the entries of $C$ and $b$.
It is not identically zero, since $P(C,e_1)=1$
when $C$ is the shift defined by $Ce_j=e_{j+1}$ for $j<m$ and $Ce_m=0$. 
%Indeed, it equals one when
%$b=e_1$ and $C$ is the shift defined by
%$Ce_j=e_{j+1}$ for $j<m$ and $Ce_m=0$.
Since the zero set of a nonzero polynomial has empty
interior, we may choose $C_k\to C$ and $b_k\to b$ such that
\[
\det[b_k,C_kb_k,\ldots,C_k^{m-1}b_k]\ne0,
\]
for all $k$.
Let $D_k\in M_{m,d-m}$ be obtained from $D$ by replacing its first
column by $b_k$, and put $B_k=(C_k\ \ D_k)$.
Then $B_k\to B$. First we show that for each $k$, 
\[
\operatorname*{span}_{\omega\in\T}
\ker(A+\omega B_k)=\C^d.
\]
To this end, we fix $k$ and suppose that $(u,v)\in\C^m\oplus\C^{d-m}$
is orthogonal to $\ker(A+\omega B_k)$ for every
$\omega\in\T$. Whenever $I_m+\omega C_k$ is invertible, note that for any $y\in\C^{d-m}$,
\[
\begin{pmatrix}
-\omega(I_m+\omega C_k)^{-1}D_ky\\
y
\end{pmatrix}
\in\ker(A+\omega B_k).
%\quad(y\in\C^{d-m}).
\]
Taking inner products with $(u,v)$ gives
\[
\langle y,v\rangle
=
\omega\left\langle
(I_m+\omega C_k)^{-1}D_ky,u
\right\rangle
\quad(y\in\C^{d-m}).
\]
Since $\det(I_m+zC_k)$ is zero for only finitely many values of $z$,
%a polynomial equal to one at $z=0$, 
the identity holds for all but finitely many points of $\T$. For each fixed $y$, both sides are rational
functions of the parameter, so the equality extends
to a rational identity:
\[
\langle y,v\rangle
=
z\left\langle
(I_m+zC_k)^{-1}D_ky,u
\right\rangle.
\]
Setting $z=0$ yields $\langle y,v\rangle=0$ for every
$y\in\C^{d-m}$, and hence $v=0$.
Expanding the inverse near zero and comparing
coefficients now gives
\[
\langle C_k^jD_ky,u\rangle=0
\quad(j\ge0,\ y\in\C^{d-m}).
\]
In particular, taking $y$ to be the first standard
basis vector of $\C^{d-m}$, we obtain
\[
\langle b_k,u\rangle
=\langle C_kb_k,u\rangle
=\cdots
=\langle C_k^{m-1}b_k,u\rangle=0.
\]
Since $b_k,C_kb_k,\ldots,C_k^{m-1}b_k$ form a basis
of $\C^m$, it follows that $u=0$. Thus the orthogonal
complement of the span of the kernels is trivial,
proving
\[
\operatorname*{span}_{\omega\in\T}
\ker(A+\omega B_k)=\C^d.
\]

The cyclicity condition also implies that
$A+zB_k=(I_m+zC_k\ \ zD_k)$ has row rank $m$ for every $z\in\C$.
Indeed, at $z=0$ the assertion is immediate. If $z\ne0$ and $(A+zB_k)^*x=0$ for some 
$x\in\C^m$, then
\[
C_k^*x=-\overline z^{-1}x,
\quad \text{and} \quad D_k^*x=0.
\]
Since $b_k$ is a column of $D_k$, then $\langle x, b_k\rangle=0$ and
\[
\langle C_k^jb_k,x\rangle=\langle b_k, C_k^{* j}x\rangle=(-1)^j z^{-j}\langle b_k, x\rangle=0
\quad(j\ge0).
\]
The cyclicity of $b_k$ gives $x=0$, proving the rank
assertion.
This completes the proof.
%Finally, transforming back by $S^{-1}$ gives the
%required perturbations for the original pair $(A,B)$.
\end{proof}
We now approximate elements of $\pdisc$ by the elements of $\pf$ utilizing the preceding perturbation
lemma. The approximation serves two purposes. First, it establishes that 
\[
\pdisc\subseteq\clpf=\clpe=\pS,
\]
a crucial step in identifying the Shilov
boundary. Second, the approximants have one-dimensional
directional defect kernels spanning $\C^d$ which 
will allow us to determine the dimension of the set of disk matrices.

%: after normalization, the perturbed
%pencils yield nearby numerical contractions whose boundary
%kernels span $\C^d$, ensuring extremality. This approximation
%result is central to our description of the Shilov boundary,
%since it gives
%\[
%\pdisc\subseteq\clpe=\pS.
%\]
%Thus, although matrices in $\pdisc$ need not themselves be
%extremal numerical contractions, they all belong to the Shilov boundary.
\begin{proposition}\label{prop:density}
Every $T\in\pdisc$ is a norm limit of matrices
$T_k\in\pdisc\cap\pf$ satisfying
\[
\dim\ker\Delta_\omega(T_k)=1,
\quad \omega\in\T,
\]
and
\[
\operatorname*{span}_{\omega\in\T}
\ker\Delta_\omega(T_k)=\C^d.
\]
Consequently, 
\[\pdisc\cup \pe\subseteq \pS.\]
\end{proposition}

\begin{proof}
Let $T\in\pdisc$. Choose its outer factorization, as in Proposition~\ref{prop:factor},
\[
\Delta_\omega(T)
=(A+\omega B)^*(A+\omega B),
\quad A,B\in M_{m,d}(\C),
\]
where
\[
A^*A+B^*B=I_d,
\ \text{ and } T=-2A^*B.
\]
Since $T\in \pdisc$, by Remark~\ref{lessrank}, $m<d$. By adjoining zero
rows, we may regard $A$ and $B$ as elements of
$M_{d-1,d}(\C)$. Choose a sequence of full row rank matrices $A_k$ in $M_{d-1, d}(\C)$ converging to $A$.
By Lemma~\ref{lem:pencil}, applied to each $A_kk$, we may choose
$B_k$ with $\|B_k-B\|<1/k$ such that
\[
\operatorname{rank}(A_k+\omega B_k)=d-1
\quad(\omega\in\T)
\]
and
\[
\operatorname*{span}_{\omega\in\T}
\ker(A_k+\omega B_k)=\C^d.
\]
Clearly,
\[
Q_k=A_k^*A_k+B_k^*B_k \rightarrow A^*A+ B^*B = I_d \quad \text{as } k\to \infty. 
\]
Thus, the matrices $Q_k$ are strictly positive
for all sufficiently large $k$. Discarding finitely many
terms, define
\[
S_k=Q_k^{-1/2},
\quad
T_k=-2S_kA_k^*B_kS_k.
\]
Then $S_k\to I_d$ and $T_k\to T$. Moreover, simple expansion shows that
\[
\Delta_\omega(T_k)
=
\bigl((A_k+\omega B_k)S_k\bigr)^*
\bigl((A_k+\omega B_k)S_k\bigr).
\]
Thus $\Delta_\omega(T_k)$ is positive semidefinite
with a one-dimensional kernel for every $\omega\in\T$.
Consequently, by Proposition~\ref{prop:disk}, $T_k\in\pdisc$.

Finally,
\[
\ker\Delta_\omega(T_k)
=S_k^{-1}\ker(A_k+\omega B_k).
\]
Since $S_k$ is invertible, these kernels span $\C^d$.
Proposition~\ref{prop:zerofree}\textup{(a)} therefore
gives $T_k\in\pf$.
\end{proof}

We are now ready to establish the main result of this section, which describes the Shilov boundary of $\Om$ and provides a determinant criterion for membership.
The proof combines the characterization of extremal numerical contractions when
$\pt\not\equiv0$ with the above approximation result.
\begin{theorem}\label{thm:boundary}
One has
\[
 \pS=\clpExt=\clpe=\clpf=\pe\cup\pdisc.
\]
Equivalently, for $T\in\clOm$,
\[
 T\in\pS\ \text{ if and only if either} \
 \pt\equiv0\ \text{or}\ \pt\text{ is zero-free in }\D,
\]
where $\pt(z)= \det(z^2T-2zI_d+T^*)$.
\end{theorem}
\begin{proof}
By Theorem~\ref{thm:shilov-closure}, $\pS=\clpe=\clpExt=\clpf$, and
Proposition~\ref{prop:density} gives $\pe\cup\pdisc\subseteq\pS$.
For reverse inclusion, let $T\in\pS$. Then there exists a sequence $T_k\in\pe$ such that $T_k$ converges to $T$. Consider the polynomials
\[
p_{T_k}(z)=\det(z^2T_k-2zI_d+T_k^*), \quad z\in\C,
\]
of degree at most $2d$ for each $k$. Each coefficient depends
continuously on the entries of $T_k$ and their conjugates, so
$p_{T_k}\to p_T$ uniformly on compact subsets of $\C$.
If infinitely many of these polynomials vanish identically, the corresponding
subsequence shows that $p_T\equiv0$, and $T\in\pdisc$.
Otherwise, discarding finitely many terms of this polynomial sequence, we conclude by Proposition~\ref{prop:zerofree}
that every $p_{T_k}$ is zero-free in $\D$.
Hurwitz's theorem implies that $p_T$ is either identically zero or zero-free
in $\D$. In the first case $T\in\pdisc$ by Proposition~\ref{prop:disk} and 
in the second case $T\in\pe$ by Proposition~\ref{prop:zerofree}.
This proves the set equality and the determinant characterization.
\end{proof}

We end this section with the following remark. 
\begin{remark}
(i) The inclusion $\pdisc\subseteq\pS$
is proper. Indeed, the identity matrix $I_d$ is in $\pe$ and therefore belongs to $\pS$,
while $W(I_d)=\{1\}$, so $I_d\notin\pdisc$.

(ii) 
The Shilov boundary need not coincide with $\pf\cup\pdisc$.
Consider
\[
T=
\begin{pmatrix}
-1&-\frac12\\[2pt]
\frac12&-\frac12
\end{pmatrix}.
\]
Writing $\omega=e^{it}$, we obtain
\[
\Delta_\omega(T)=
\begin{pmatrix}
1+\cos t&\frac{i}{2}\sin t\\[2pt]
-\frac{i}{2}\sin t&1+\frac12\cos t
\end{pmatrix},
\quad
\det\Delta_\omega(T)=\frac34(1+\cos t)^2.
\]
Both diagonal entries are nonnegative, and the determinant
is nonnegative. Hence $\Delta_\omega(T)\succeq0$ for every
$\omega\in\T$, so $T$ is a numerical contraction.

Moreover,
\[
p_T(z)=\det(z^2T-2zI_2+T^*)=\frac34(z+1)^4.
\]
Since $p_T$ has no zeros in $\D$,
Proposition~\ref{prop:zerofree} gives $T\in\pe\subseteq\pS$.

The determinant computation shows that $\Delta_\omega(T)$
is invertible unless $\omega=-1$, while
\[
\Delta_{-1}(T)=
\begin{pmatrix}
0&0\\
0&\frac12
\end{pmatrix}.
\]
Consequently,
\[
\operatorname*{span}_{\omega\in\T}
\ker\Delta_\omega(T)=\C e_1\ne\C^2,
\]
so $T$ does not have the full basis property.
Finally,
\[
\Ree T=\operatorname{diag} (-1,-1/2 )
\]
implies
$W(T)\subseteq\{z\in\C:\Ree z\le-\frac12\}$,
and therefore $T\notin\pdisc$.
Thus
\[
T\in\pS\setminus(\pf\cup\pdisc).
\]

(iii) Although membership in $\pdisc$ is characterized
by the numerical range, one may ask whether the same is true
for $\pS\setminus\pdisc$.
In general, the answer is negative. Consider
\[
T_1=\operatorname{diag}(1,-1,1),
\quad
T_2=\operatorname{diag}(1,-1,0).
\]
Both matrices have the numerical range $[-1,1]$, so neither
belongs to $\pdisc$. However, $T_1$ is
unitary and therefore it is an extremal numerical contraction, whereas
\[
p_{T_2}(z)=2z(z-1)^2(z+1)^2
\]
is not identically zero and vanishes at $z=0$.
The determinant criterion, therefore, gives
$T_2\notin\pS$.
Thus, membership in
$\pS\setminus\pdisc$
cannot, in general, be determined solely from the numerical range.
\end{remark}

\section{The full automorphism group}\label{sec:automorphisms}
In this section, we determine the full group of biholomorphic
automorphisms of the numerical radius unit ball $\Om$ denoted by $\Aut(\Om)$.
The main step is to show that the orbit of the origin is trivial,
or equivalently, that every automorphism fixes the origin.
Our argument combines Cartan's uniqueness and linearity theorems
with a structural theorem of Kaup and Upmeier and the geometry
of certain two-dimensional linear sections of $\Om$. These
sections are biholomorphic to the unit ball of $\ell^1_2$,
the space $\C^2$ equipped with the norm
\[
\|(z,w)\|_1=|z|+|w|.
\]
The fact that every automorphism of this ball fixes the origin
provides the rigidity needed to constrain the orbit of zero
in $\Om$. We begin by recalling Cartan's uniqueness and
linearity theorems; see
\cite[Theorems~2.1.1 and~2.1.3]{Rudin}. 
\begin{theorem}[Cartan's uniqueness and linearity theorems]\label{thm:cartan}
Let $D\subset\C^N$ be a bounded domain.
\begin{enumerate}
\item[\textup{(1)}] If $f:D\to D$ is holomorphic with $f(a)=a$ and $f'(a)=I$ for some $a\in D$, then
$f=\id_D$.
\item[\textup{(2)}] If $D_1,D_2\subset\C^N$ are bounded circular domains containing the origin
and $f:D_1\to D_2$ is biholomorphic with $f(0)=0$, then $f$ is
the restriction of an invertible complex-linear map on $\C^N$.
\end{enumerate}
\end{theorem}

We also record the following standard consequence of Cartan's uniqueness
theorem concerning symmetries at points in the automorphism orbit
of zero. Although this observation is likely to be known to experts, we include a proof for completeness.
\begin{lemma}\label{lem:symmetry}
Let $D$ be a bounded circular domain containing zero.
If $a=\phi(0)$ for some $\phi\in\Aut(D)$, there is a unique
$\varphi_a\in\Aut(D)$ satisfying
\[
 \varphi_a(a)=a,\quad \varphi_a'(a)=-I,\ \text{ and } \varphi_a^2=\id_D.
\]
Every $g\in\Aut(D)$ with $g(a)=a$ commutes with $\varphi_a$.
%For a norm ball, the subspace $V$ in Theorem~\ref{thm:KU} is invariant
%under all complex-linear automorphisms of the ball.
\end{lemma}
\begin{proof}
Since $D$ is circular, the map $\iota(z)=-z$ belongs to
$\Aut(D)$. Choose $\phi\in\Aut(D)$ with $\phi(0)=a$ and set
\[
\varphi_a=\phi\circ\iota\circ\phi^{-1}.
\]
Then $\varphi_a(a)=a$, $\varphi_a'(a)=-I$, and $\varphi_a^2=\id_D$.
If $\psi\in\Aut(D)$ also satisfies $\psi(a)=a$ and $\psi'(a)=-I$,
then $\psi^{-1}\circ \varphi_a$ fixes $a$ and has derivative $I$ at $a$.
Then by part (1) of Theorem~\ref{thm:cartan}, we get $\psi=\varphi_a$.

If $g\in\Aut(D)$ fixes $a$, then $g\circ \varphi_a\circ g^{-1}$
also fixes $a$ and has derivative $-I$ at $a$. By uniqueness,
\[
g\circ \varphi_a\circ g^{-1}=\varphi_a,
\]
so $g$ commutes with $\varphi_a$.
%Finally, let $L$ be a complex-linear automorphism of $B_X$.
%Since $L(0)=0$, composition with $L$ preserves the orbit of zero.
%Theorem~\ref{thm:KU} therefore gives
%\[
%L(V\cap B_X)=V\cap B_X.
%\]
%As $V=\operatorname{span}_{\mathbb C}(V\cap B_X)$ and $L$ is
%complex-linear, it follows that $L(V)=V$.
\end{proof}

%Our classification of the automorphisms of the numerical radius unit ball $\Om$ relies on understanding the orbit of the origin under $\Aut(\Om)$. 
The following theorem of Kaup and Upmeier
provides a structural description of this orbit for the open unit
ball of any complex Banach space. We need it only for finite-dimensional case.
\begin{theorem}[{\cite[Proposition~1]{KU}}]\label{thm:KU}
Let $B_X$ be the open unit ball of a complex Banach space $X$.
There is a closed complex linear subspace $V\subseteq X$ such that
\[
 \{\phi(0):\phi\in\Aut(B_X)\}=V\cap B_X.
\]
\end{theorem}
\begin{remark}
(i) The subspace $V$ in Theorem~\ref{thm:KU} is called the {\em symmetric part} of $X$, and is unique as any subspace is uniquely determined by its intersection with the unit ball. In fact, $V\cap B_X$ is a bounded symmetric domain in $V$ on which $\Aut(B_X)$ acts transitively.

(ii) The subspace $V$ is invariant under
every complex-linear automorphism of $B_X$. Indeed, if $L$
is such an automorphism, then 
%composition with $L$ preserves
%the automorphism orbit of zero, and hence
\[
L(V\cap B_X)
=L\bigl(\{\phi(0):\phi\in\Aut(B_X)\}\bigr)
=\{\phi(0):\phi\in\Aut(B_X)\}
=V\cap B_X.
\]
Since $V=\operatorname{span}_{\mathbb C}(V\cap B_X)$,
linearity gives $L(V)=V$.
\end{remark}

\subsection{Two linear sections of $\Om$ and their automorphism group}
Let $\mathcal B$ denote the open unit ball of $\ell^1_2$, that is,
\[
\mathcal B=\{(z,w)\in\C^2:|z|+|w|<1\}.
\]
The domain $\mathcal B$ enters our discussion through certain
two-dimensional linear sections of $\Om$, each of which is biholomorphic to $\mathcal B$. The following lemma
provides explicit linear biholomorphisms between $\mathcal B$
and these sections, allowing us to describe their automorphisms
using that of $\mathcal B$. 
%apply the preceding
%description of $\Aut(\mathcal B)$.
\begin{lemma}\label{lem:section}
Let $E_{ij}$ denote the matrix units in $M_d$,
and set \[
\mathcal F=\operatorname{span}\{E_{12},E_{21}\} \subseteq M_d, \quad \mathcal S=\operatorname{span}\{I_d, E_{12}\} \subseteq M_d.
\]
Then the following statements are true.
\begin{itemize}
\item[\textup{(a)}]
The linear isomorphism
\[
J:\C^2\to\mathcal F,\quad
J(z,w):=2zE_{12}+2wE_{21},
\]
restricts to a biholomorphism from $\mathcal B$ onto
$\mathcal F\cap\Om$.
\item[\textup{(b)}]
The linear isomorphism 
\[
\tilde{J}:\C^2\to\mathcal S,\quad
\tilde{J}(z,w):=zI_d+2wE_{21},
\]
restrict to a biholomorphism from $\mathcal B$ onto $\mathcal S\cap \Om$. 
\end{itemize}
\end{lemma}
\begin{proof}
Clearly, the map $J$ is holomorphic and is an isomorphism. It is enough to prove that $J$ maps $\mathcal B$ onto $\mathcal F\cap\Om$. We prove this by showing that 
\[
 \nu(zE_{12}+wE_{21})=\frac{|z|+|w|}{2},\quad (z,w)\in\C^2.
\]
 To this end, for any unit vector $x=(x_1,\ldots,x_d)\in\C^d$,
\[
\bigl|\langle (zE_{12}+wE_{21})x,x\rangle\bigr|
=\bigl|zx_2\overline{x_1}+wx_1\overline{x_2}\bigr|
\le \left(|z|+|w|\right)|x_1||x_2|
\le \frac{|z|+|w|}{2}.
\]
Thus $\nu(zE_{12}+wE_{21})\le (|z|+|w|)/2$.

For the reverse inequality, choose $\theta\in\mathbb R$ so that
$ze^{-i\theta}$ and $we^{i\theta}$ have the same argument
when both are nonzero; if either is zero, any $\theta$ will do.
For the unit vector
\[
x=\frac{1}{\sqrt2}(e^{i\theta},1,0,\ldots,0),
\]
we then have
\[
\bigl|\langle (zE_{12}+wE_{21})x,x\rangle\bigr|
=\frac12\bigl|ze^{-i\theta}+we^{i\theta}\bigr|
=\frac{|z|+|w|}{2}.
\]
This proves the asserted equality, and part (a).

Since the numerical range of $2wE_{12}$ is the closed disk
centred at zero with radius $|w|$, we have
\[
\nu(zI_d+2wE_{12})=|z|+|w|.
\]
Consequently, the map $\tilde{J}$ maps $\mathcal B$ onto $\mathcal S\cap \Om$. This completes the proof.
\end{proof}
We now realize one of the linear sections considered above as a fixed point subspace of a linear automorphism. 
\begin{lemma}\label{lem:offdiagonal}
%Let $E_{jk}$ be the matrix units. 
%For $z,w\in\C$,
%\[
% \nu(zE_{12}+wE_{21})=\frac{|z|+|w|}{2}.
%\]
Consider the linear map $L: M_d\to M_d$ defined by 
\[
L(T)=-U_0TU_0^*,
\quad U_0=\diag(1,-1,i,\ldots,i).
\]
Then the following holds. 
\begin{enumerate}
    \item[\textup{(i)}] The space of fixed points of $L$ is $\mathcal F=\operatorname{span}\{E_{12},E_{21}\}$. 
\item[\textup{(ii)}] The restriction of $L$ to $\Om$ is an automorphism of $\Om$.
\end{enumerate}
%The subspace $\mathcal F=\Span\{E_{12},E_{21}\}$ is the fixed-point
%subspace of the linear automorphism
%$L(T)=-U_0TU_0^*$, where
%$U_0=\diag(1,-1,i,\ldots,i)$.
%For $d=2$ the last entries are absent.
\end{lemma}
\begin{proof}
Write $U_0=\diag(u_1,\ldots,u_d)$, where
$u_1=1$, $u_2=-1$, and $u_j=i$ for $j\ge3$.
Since
%\[
%U_0E_{jk}U_0^*=u_j\overline{u_k}E_{jk},
%\]
%we have
\[
L(E_{jk})=-u_j\overline{u_k}E_{jk},
\]
 for $T=\sum_{j,k=1}^d t_{jk}E_{jk}$, 
\[
L(T)=T
\ \text{ if and only if }
(1+u_j\overline{u_k})t_{jk}=0
\quad\text{for all } 1\le j,k \le d.
\]
Thus $t_{jk}$ can be nonzero only when
$u_j=-u_k$. By the choice of $u_j$'s this is possible if and only if 
$(j,k)=(1,2)$ and $(j,k)=(2,1)$.
Hence, it follows that
\[
\{T\in M_d:L(T)=T\}
=\{zE_{12}+wE_{21}:z,w\in\C\}
=\mathcal F.
\]
Item (ii) follows from the fact that the map $L$ is one of the few types of numerical radius preserving map.
%If the diagonal entries of $U_0$ are $u_j$, then
%$L(E_{jk})=-u_j\overline u_k E_{jk}$.
%The multiplier is one exactly for $(j,k)=(1,2),(2,1)$.
%Thus the fixed-point subspace is precisely $\mathcal F$.
\end{proof}

The preceding isomorphisms $J$ and $\tilde{J}$ imply that the automorphism groups
of the sections $\mathcal{F} \cap \Om$ and $\mathcal{S} \cap \Om$ are all isomorphic to $\Aut(\mathcal B)$.
The following lemma describes $\Aut(\mathcal B)$ which is a special case
of the classification of automorphisms of generalized
pseudoellipsoids obtained by Dini and Selvaggi Primicerio
\cite[Corollary~1.2]{DSP}. Indeed, taking $n=2$ and
$\alpha_1=\alpha_2=\tfrac12$ in their result we find that every
automorphism of $\mathcal B$ is a composition of coordinate
rotations and a coordinate permutation. 
%We record the
%consequence needed below.

\begin{lemma}[{\cite[Corollary~1.2]{DSP}}]\label{lem:l1}
Every automorphism of $\mathcal B$ fixes the origin and is
the restriction of an invertible linear map on $\C^2$.
\end{lemma}

\subsection{The orbit of the origin and the automorphism group of $\Om$}
We now determine the orbit of the origin under $\Aut(\Om)$.
As a first step, we show that this orbit consists of scalar
matrices. Our approach uses linear sections of $\Om$ that are
biholomorphic to the unit ball of $\ell^1_2$, as described in Lemma~\ref{lem:section}. We use the rigidity of the automorphism groups of these sections to constrain the orbit of the origin. In fact, we will show that this orbit is trivial. Set
\[
\Aut(\Om)\cdot 0
=\{\varphi(0):\varphi\in\Aut(\Om)\},
\quad
V=\{\lambda\varphi(0):\lambda\in\mathbb C,\ \varphi\in\Aut(\Om)\}.
\]
By Theorem~\ref{thm:KU}, \(V\) is a complex linear subspace of \(M_d\), called the symmetric part of \((M_d,\nu)\), and
\[
\Aut(\Om)\cdot 0=V\cap\Om.
\]
%By realizing such
%a section as the fixed-point set of a linear automorphism,
%we use the rigidity of its automorphism group to constrain
%the orbit of the origin. 

\begin{proposition}\label{prop:scalar-orbit}
For the numerical radius ball $\Om$, the symmetric part $V$ of the Banach space $(M_d, \nu)$ satisfies $V\subseteq\C I_d$.
\end{proposition}
\begin{proof}
%The assertion is immediate when $d=1$, so assume $d\ge2$.
Let $\mathcal F=\operatorname{span}\{E_{12},E_{21}\}$. We show that $V\cap\mathcal F=\{0\}$. Suppose, to the contrary,
that there exists a nonzero $A\in V\cap\mathcal F$.
Choose $t>0$ sufficiently small that $a:=tA\in\Om$.
Then by Theorem~\ref{thm:KU} $a$ is a nonzero element of $V\cap\mathcal F\cap \Aut(\Om)\cdot 0$.
%By Theorem~\ref{thm:KU}, $a$ belongs to the automorphism orbit of zero.
Lemma~\ref{lem:symmetry} therefore provides $\varphi_a\in\Aut(\Om)$ satisfying
\[
\varphi_a(a)=a,\quad \varphi_a'(a)=-I, \ \text{ and } \varphi_a^2=\id_{\Om}.
\]

Let $L$ be the linear automorphism from
Lemma~\ref{lem:offdiagonal}. Since $a\in\mathcal F$ and
$\mathcal F$ is the fixed-point subspace of $L$, we have
$L(a)=a$. Lemma~\ref{lem:symmetry} now implies that
$L$ commutes with $\varphi_a$. Consequently, for every
$T\in\mathcal F\cap\Om$,
\[
L(\varphi_a(T))=\varphi_a(L(T))=\varphi_a(T).
\]
Thus $\varphi_a(T)$ is fixed by $L$, and hence belongs to
$\mathcal F\cap\Om$. We have proved that
\[
\varphi_a(\mathcal F\cap\Om)\subseteq\mathcal F\cap\Om.
\]
Since $\varphi_a^2=\id_{\Om}$, this inclusion is an equality.
Therefore the restriction
\[
\phi:=\varphi_a|_{\mathcal F\cap\Om}
\]
is a biholomorphic automorphism of $\mathcal F\cap\Om$. Then by Lemma~\ref{lem:section},
%Consider the complex-linear isomorphism
%\[
%J:\C^2\longrightarrow\mathcal F,\quad
%J(z,w)=2zE_{12}+2wE_{21}.
%\]
%By Lemma~\ref{lem:offdiagonal},
%\[
%\nu(J(z,w))=|z|+|w|,
%\]
%so $J$ maps $\mathcal B$ biholomorphically onto
%$\mathcal F\cap\Om$. Hence
$J^{-1}\circ \phi\circ J\in\Aut(\mathcal B)$.
Lemma~\ref{lem:l1} shows that this map is complex-linear.
Consequently, $\phi$ is the restriction of a complex-linear
map $\Phi:\mathcal F\to\mathcal F$.
The derivative of a linear map is the map itself. Since
$a\in\mathcal F\cap\Om$, we obtain
\[
\Phi=\phi'(a)=\varphi_a'(a)|_{\mathcal F}=-I_{\mathcal F}.
\]
It follows that $\phi(a)=\Phi(a)=-a$. On the other hand,
$\phi(a)=\varphi_a(a)=a$, so $a=0$, contradicting $a\ne0$. Therefore $V\cap\mathcal F=\{0\}$.
%First, $E_{12}$ cannot belong to $V$.
%Otherwise choose $0<t<1$ and set $a=tE_{12}$.
%Then $\nu(a)=t/2<1$ and $a\in V\cap\Om$, so $s_a$ exists.
%The map $L$ in Lemma~\ref{lem:offdiagonal} fixes $a$, hence commutes
%with $s_a$. If $T\in\mathcal F\cap\Om$, then
%$L(s_a(T))=s_a(L(T))=s_a(T)$, so %$s_a(T)\in\mathcal F$.
%Since $s_a$ is its own inverse, its restriction is an automorphism of
%$\mathcal F\cap\Om$.
%Under the linear coordinates
%$(z,w)\mapsto2zE_{12}+2wE_{21}$, this section is $\mathcal B$.
%Lemma~\ref{lem:l1} makes the restriction linear.
%Its derivative is $-I$ on $\mathcal F$, so it equals $-\id$ there.
%It cannot then fix the nonzero point $a$, a contradiction.

Let $L$ be the linear automorphism from
Lemma~\ref{lem:offdiagonal}. Since $U_0^4=I_d$, we have
$L^4=\id_{M_d}$. Thus
\[
P:=\frac14(\id_{M_d}+L+L^2+L^3)
\]
is the projection onto the fixed-point subspace $\mathcal F$.
More explicitly, for $T=(t_{jk})\in M_d$,
\[
P(T)=t_{12}E_{12}+t_{21}E_{21}.
\]
Since $V$ is linear and invariant under $L$, we have
$P(V)\subseteq V\cap\mathcal F=\{0\}$.
Consequently, every $T\in V$ satisfies $t_{12}=t_{21}=0$.

Now fix $T\in V$. Unitary conjugations preserve the numerical
radius, so $U^*TU\in V$ for every unitary matrix $U$.
Applying the preceding observation to $U^*TU$ gives
\[
\langle Tx,y\rangle=0
\ \text{ whenever }x,y\in\C^d
\text{ are orthogonal unit vectors}.
\]
Indeed, we may take $x$ and $y$ as the first two columns of $U$.
It follows that $Tx\in\C x$ for every nonzero $x\in\C^d$.
Thus every nonzero vector is an eigenvector of $T$, which forces
$T$ to be a scalar multiple of the identity.
Therefore $V\subseteq\C I_d$.
\end{proof}

To eliminate the remaining scalar direction, we use another
linear section of $\Om$ biholomorphic to the unit ball of $\ell^1_2$,
this time containing the identity matrix. Showing that a
symmetry centred at a scalar matrix preserves this section
completes the argument.
\begin{theorem}\label{thm:origin}
Every biholomorphic automorphism of $\Om$ fixes zero.
\end{theorem}
\begin{proof}
It is enough to prove that the symmetric part $V=\{0\}$. By Proposition~\ref{prop:scalar-orbit}, 
$V\subseteq \C I_d$. If $V\ne\{0\}$, then $V=\C I_d$. Choose $0<r<1$ and
set $a=rI_d$. By Theorem~\ref{thm:KU} and
Lemma~\ref{lem:symmetry}, there exists 
$\varphi_a\in\Aut(\Om)$ satisfying
\[
\varphi_a(a)=a,\quad \varphi_a'(a)=-I, \quad \varphi_a^2=\id_{\Om} .
\]
Every unitary conjugation fixes $a$, and hence commutes
with $\varphi_a$. Thus
\begin{equation}\label{eq:unitary-equivariance}
\varphi_a(UTU^*)=U\varphi_a(T)U^*
\quad(T\in\Om,\ U\text{ unitary}).
\end{equation}

Consider the subspace
\[
\mathcal S=\operatorname{span}\{I_d,E_{12}\}.
\]
%Since the numerical range of $2wE_{12}$ is the closed disc
%centred at zero with radius $|w|$, we have
%\[
%\nu(zI_d+2wE_{12})=|z|+|w|.
%\]
%Consequently, the complex-linear map
%\[
%J(z,w)=zI_d+2wE_{12}
%\]
%maps $\mathcal B$ biholomorphically onto
%$\mathcal S\cap\Om$.

We claim that $\varphi_a$ preserves the linear section $\mathcal S\cap\Om$.
Fix $z\in\D$ and expand
\[
\varphi_a(zI_d+2wE_{12})
=\sum_{n=0}^{\infty}A_n(z)w^n,
\quad |w|<1-|z|.
\]
By \eqref{eq:unitary-equivariance}, $\varphi_a(zI_d)$
commutes with every unitary matrix. Hence $A_0(z)$ is scalar.
Now put
\[
U_\theta=\diag(e^{i\theta},e^{-i\theta},1,\ldots,1).
\]
%$D=\diag(\lambda_1,\lambda_2\dots,\lambda_d)$, we observe that  $DE_{rj}D^*=\lambda_r\bar{\lambda}_jE_{rj}$.
It is easy to check that for $1\le r, j \le d$,
\begin{align} \label{eq:U-theta}
    U_\theta E_{rj}U_\theta^*=e^{ik\theta}E_{rj} \quad \text{for some } k\in\{-2,-1,0,1,2\}
\end{align}
%In particular, $U_\theta E_{12}U_\theta^*=e^{2i\theta}E_{12}$ and the constant $e^{2i\theta}$ occurs only on $E_{12}$.
Comparing the Taylor coefficients in \eqref{eq:unitary-equivariance} we get
\[
U_\theta A_n(z)U_\theta^*
=e^{2in\theta}A_n(z)
\quad(\theta\in\mathbb R).
\]
Note that for any $A=(a_{rj})\in M_d$ satisfying $U_\theta A U_\theta^* = e^{2in\theta} A$ for each $\theta\in \mathbb R$, we have 
\begin{align*}
   \sum_{r, j=1}^d a_{rj} U_\theta E_{rj} U_\theta^* = e^{2in\theta} \sum_{r, j=1}^d a_{rj} E_{rj}  
\end{align*}
Thus, for $n\ge 2$, the relations in \eqref{eq:U-theta} imply that $a_{rj}=0$ for all $1\le r, j \le d$, proving $A=0$. Moreover, \eqref{eq:U-theta} holds with $k=2$ precisely when $r=1$ and $j=2$. Hence,
\[
A_1(z)\in\C E_{12},
\quad A_n(z)=0\quad(n\ge2).
\]
This proves that
$\varphi_a(\mathcal S\cap\Om)\subseteq\mathcal S\cap\Om$.
Since $\varphi_a^2=\id_{\Om}$, its restriction is
an automorphism of $\mathcal S\cap\Om$. 

By part (b) of Lemma~\ref{lem:section}, $\mathcal S\cap\Om$ is biholomorphic to $\mathcal B$ via a linear map $\tilde{J}$.
Under the identification $\tilde{J}$, the restriction
$h=\varphi_a|_{\mathcal S\cap\Om}$ corresponds to an automorphism
of $\mathcal B$, so it is the restriction of a linear map
$H:\mathcal S\to\mathcal S$ by Lemma~\ref{lem:l1}.
Since a linear map equals its derivative,
\[
H=h'(a)=\varphi_a'(a)|_{\mathcal S}=-I_{\mathcal S}.
\]
Thus $\varphi_a(a)=-a$, whereas $\varphi_a(a)=a$,
contradicting $a\ne0$. This completes the proof.
\end{proof}

We are now all set to establish the main result of this section, which describes the automorphisms of $\Om$ completely. 
\begin{theorem}\label{thm:aut}
Every automorphism of $\Om$ is exactly one of the two types:
\[
 T\mapsto\omega UTU^*,\quad \text{and} \quad 
 T\mapsto\omega UT^{\mathsf T}U^*,
 \quad \text{for } \omega\in\T,\quad U\in\UU.
\]
Within either type, $\omega$ is unique and $U$ is unique up to a scalar
unitary multiple.
\end{theorem}
\begin{proof}
Let $\phi\in\Aut(\Om)$. By the preceding theorem, $\phi(0)=0$.
Since $\Om$ is bounded and circular, Theorem ~\ref{thm:cartan} implies that $\phi$ is the restriction of an invertible linear map $\Phi:M_d\to M_d$. As $\Phi$ maps the numerical
radius unit ball onto itself, for every
$T\in M_d$ and $t>0$,
\[
\nu(T)<t
\quad\Longleftrightarrow\quad
\frac 1tT\in\Om
\quad\Longleftrightarrow\quad
\frac1t\Phi(T)\in\Om
\quad\Longleftrightarrow\quad
\nu(\Phi(T))<t.
\]
Hence $\nu(\Phi(T))=\nu(T)$ for every $T\in M_d$.
%it preserves its Minkowski
%functional:
%\[
%\nu(\Phi(T))=\nu(T)\quad(T\in M_d).
%\]
Li's classification of linear numerical-radius preservers
\cite[Theorem~1]{Li} therefore gives
\[
\Phi(T)=\omega UTU^*
\quad\text{or}\quad
\Phi(T)=\omega UT^{\mathsf T}U^*,
%\quad \omega\in\T,\ U\in\UU.
\]
where $\omega\in\T$ and $U\in\UU$.

Conversely, every map of either form is invertible and linear
and preserves the numerical radius, so its restriction to
$\Om$ is an automorphism.

We next verify the uniqueness assertion. Within either type, evaluating the
linear extension at $I_d$ determines $\omega$, since
$\Phi(I_d)=\omega I_d$. If two unitaries $U$ and $W$ give
the same map of that type, then
\[
UTU^*=WTW^*\quad(T\in M_d),
\]
where, for the second type, we use the surjectivity of
transposition. Thus $W^*U$ commutes with every matrix and
must be a scalar multiple of $I_d$. Since $W^*U$ is unitary,
that scalar is unimodular.

Finally, the two types of automorphisms cannot coincide. Otherwise, evaluating
their linear extensions at $I_d$ first identifies their
unimodular factors, and rearranging gives
\[
T^{\mathsf T}=QTQ^*\quad(T\in M_d)
\]
for some unitary $Q$. This would make transposition
multiplicative. Since transposition reverses products, it
would follow that all matrices commute, contradicting
$d\ge2$.
\end{proof}

\section{Geometric and algebraic consequences}\label{sec:consequences}

We explore some geometric and algebraic consequences of the characterization of $\Aut(\Om)$. First we show that the origin is intrinsically
distinguished and that $\Om$ is inhomogeneous. We then establish
the rigidity of its bounded circular realizations and rule out
any Reinhardt realization. Finally, we study the induced action
on the boundary. Transformation laws for the numerical range
and the determinant polynomial connect this action with our
description of the Shilov boundary and distinguish its
automorphism orbits.

\subsection{Geometric consequences} We begin with geometric consequences of the automorphism group.  
\begin{corollary}
\label{cor:center}
The origin is the unique point of $\Om$ fixed
by every automorphism. It is also the unique point $a\in\Om$
for which there exists $\varphi\in\Aut(\Om)$ satisfying
\[
\varphi(a)=a,
\quad \varphi'(a)=-I_{M_d}.
\]
Moreover, $\Om$ is not homogeneous and is not biholomorphic
to any bounded homogeneous domain. In particular, it is not
biholomorphic to a bounded symmetric domain.
\end{corollary}

\begin{proof}
By Theorem~\ref{thm:aut}, every automorphism of $\Om$ fixes
the origin. Since $T\mapsto-T$ is an automorphism whose only
fixed point is zero, the origin is the unique common fixed
point of $\Aut(\Om)$.

The automorphism $T\mapsto -T$ fixes zero and has derivative $-I_{M_d}$.
Conversely, suppose that $\varphi\in\Aut(\Om)$ satisfies
$\varphi(a)=a$ and $\varphi'(a)=-I_{M_d}$ for some $a\in\Om$.
By Theorem~\ref{thm:aut}, $\varphi$ is the restriction of a linear
map and therefore equals its derivative. Hence $\varphi(T)=-T$,
and in particular
\[
a=\varphi(a)=-a,
\]
and so $a=0$.

A domain is homogeneous if its automorphism group acts
transitively on it. Since the orbit of zero in $\Om$ is
the singleton $\{0\}$, the domain $\Om$ is not homogeneous.
Homogeneity is invariant under biholomorphisms.
%: a
%biholomorphism $F:\Om\to D$ identifies the automorphism
%groups by
%\[
%g\longmapsto F\circ g\circ F^{-1}
%\]
%and carries their orbits onto one another. 
Thus $\Om$
cannot be biholomorphic to a bounded homogeneous domain.

Finally, since every bounded symmetric domain is homogeneous, $\Om$
is not biholomorphic to a bounded symmetric domain.
%if $\Om$ were biholomorphic to a bounded symmetric
%domain, conjugating its point symmetries by a biholomorphism
%would give, at every $a\in\Om$, an automorphism fixing $a$
%with derivative $-I_{M_d}$. This contradicts the
%uniqueness established above.
\end{proof}

The automorphism group of a bounded domain, equipped with the compact-open topology, is a Lie group. Below, we identify $\Aut(\Om)$ explicitly and
describe its topological properties. For a matrix $T=(T_{ij})\in M_d$,
we denote its entrywise complex conjugate by
$\overline{T}=(\overline{T_{ij}})$. Recall also that a compact, connected and abelian subgroup of a Lie group is called a torus subgroup.
\begin{proposition}\label{prop:group}
The group $\Aut(\Om)$ is a compact
Lie group isomorphic to
\[
(\T\times\PU)\rtimes\mathbb Z_2,
\quad
\PU=\UU/\{\eta I_d:\eta\in\T\},
\]
where the nontrivial element of $\mathbb Z_2$ acts by
\[
(\omega,[U])\longmapsto(\omega,[\overline U]).
\]
The Lie group $\Aut(\Om)$ has real dimension $d^2$ and has exactly two
connected components, the identity component being isomorphic to $\T\times\PU$.
Moreover, the largest dimension of a torus subgroup is $d$. 
\end{proposition}

\begin{proof}
For $\omega\in\T$ and $U\in\UU$, write
\[
\Phi_{\omega,U}(T)=\omega UTU^*,
\quad
\tau(T)=T^{\mathsf T}.
\]
By Theorem~\ref{thm:aut}, every automorphism of $\Om$ has
a unique representation
\[
\Phi_{\omega,U}\circ\tau^\varepsilon,
\quad \varepsilon\in\{0,1\},
\]
where $\omega$ and the class $[U]\in\PU$ are uniquely determined.
Since
\[
\Phi_{\omega,U}\circ\Phi_{\eta,V}
=\Phi_{\omega\eta,UV},
\]
the maps $\Phi_{\omega,U}$ form a subgroup $H$ naturally
isomorphic to $\T\times\PU$.

Moreover, $\tau^2= I_{M_d}$, and
\[
\begin{aligned}
(\tau\circ\Phi_{\omega,U}\circ\tau)(T)
&=(\omega UT^{\mathsf T}U^*)^{\mathsf T}\\
&=\omega\overline U\,T\,U^{\mathsf T}
=\Phi_{\omega,\overline U}(T).
\end{aligned}
\]
Thus conjugation by $\tau$ acts on $H$ by
\[
(\omega,[U])\longmapsto(\omega,[\overline U]),
\]
which proves the group isomorphism
\[
\Aut(\Om)\cong(\T\times\PU)\rtimes\mathbb Z_2.
\]
Since the parametrization is a continuous bijection from a compact
space onto the Hausdorff space $\Aut(\Om)$, it is a homeomorphism.
Both the parametrization and its inverse are therefore continuous
homomorphisms between Lie groups, and hence are smooth by
\cite[Theorem~3.39, p.~109]{Warner}. Thus the parametrization is
an isomorphism of Lie groups.

Both $\T$ and $\PU$ are connected, the latter being a quotient
of the connected group $\UU$. Hence $H$ is connected.
The semidirect product has underlying space
$H\times \{\tau^0, \tau\}$, so $\Aut(\Om)$ has exactly two connected
components, with identity component $H$.

The Lie algebra of $\UU$ consists of the skew-Hermitian
$d\times d$ matrices and has real dimension $d^2$.
Quotienting by the one-dimensional subgroup of scalar
unitaries gives
\[
\dim_{\mathbb R}\PU=d^2-1.
\]
Consequently,
\[
\dim_{\mathbb R}\Aut(\Om)
=\dim_{\mathbb R}\T+\dim_{\mathbb R}\PU
=1+(d^2-1)=d^2.
\]

Finally, every torus subgroup is connected and therefore lies
in $H$. The image of the diagonal unitary subgroup in $\PU$
is a torus of dimension $d-1$. Its product with $\T$ gives
a torus subgroup of $H$ of dimension $d$.
Conversely, the Lie algebra of any torus subgroup is an
abelian subalgebra of
\[
i\mathbb R\oplus\mathfrak{su}(d),
\]
where $\mathfrak{su}(d)$ consists of the traceless
skew-Hermitian matrices. Commuting skew-Hermitian matrices
are simultaneously unitarily diagonalizable, so every
abelian subalgebra of $\mathfrak{su}(d)$ has dimension at
most $d-1$. Thus every torus subgroup has dimension at
most $1+(d-1)=d$, proving the final assertion.
\end{proof}
Biholomorphic equivalence generally allows nonlinear changes
of coordinates. For $\Om$, however, equivalence with a bounded
circular domain containing zero reduces to linear equivalence.
The following result therefore allows linear and convex
geometry to provide obstructions to such realizations.
\begin{theorem}
\label{thm:circular}
Let $D\subset\C^{d^2}$ $(d\ge 2)$ be a bounded circular
domain containing zero. Every biholomorphism $F:\Om\to D$
satisfies $F(0)=0$ and is the restriction of an invertible
linear map from $M_d$ onto $\C^{d^2}$.
\end{theorem}

\begin{proof}
For each $\theta\in\mathbb R$, circularity of $D$ implies that
\[
R_\theta(z)=e^{i\theta}z
\]
is an automorphism of $D$. Hence
$F^{-1}\circ R_\theta\circ F$ is an automorphism of $\Om$
and therefore fixes zero by Theorem~\ref{thm:aut}. It follows
that
\[
e^{i\theta}F(0)=F(0)
\quad(\theta\in\mathbb R),
\]
so $F(0)=0$. Since $\Om$ and $D$ are bounded circular
domains containing zero, part (2) of Theorem~\ref{thm:cartan} implies that $F$ is the
restriction of an invertible linear map.
\end{proof}
Although $\Om$ is circular, it is not Reinhardt in its standard
matrix-entry coordinates. The following result shows that no
biholomorphic change of coordinates can make it Reinhardt.
Thus, the absence of independent rotations in all coordinates
is an intrinsic feature of its biholomorphic geometry.
\begin{theorem}\label{thm:reinhardt}
The domain $\Om$ is not biholomorphic to any
Reinhardt domain.
%in $\C^{d^2}$.
\end{theorem}

\begin{proof}
Suppose that $F:\Om\to D$ is a biholomorphism onto a
Reinhardt domain $D\subset\C^{d^2}$. The coordinate rotations
\[
R_\lambda(z_1,\ldots,z_{d^2})
=(\lambda_1z_1,\ldots,\lambda_{d^2}z_{d^2}),
\quad \lambda=(\lambda_1, \ldots, \lambda_{d^2})\in\T^{d^2},
\]
form a torus subgroup of $\Aut(D)$ of dimension $d^2$.
The action is faithful because $D$ is open and hence is
not contained in any coordinate hyperplane.

Conjugation by $F$ therefore embeds this torus into
$\Aut(\Om)$ via
\[
\lambda\longmapsto F^{-1}\circ R_\lambda\circ F.
\]
However, Proposition~\ref{prop:group} shows that every
torus subgroup of $\Aut(\Om)$ has dimension at most $d$.
This contradicts $d^2>d$ for $d\ge2$.
\end{proof}
\subsection{Boundary geometry}
The automorphism classification connects the biholomorphic
geometry of $\Om$ with the boundary descriptions obtained
earlier. In particular, the numerical range and the determinant
polynomial have explicit transformation laws, which show that
the distinguished boundary subsets are invariant under
automorphisms.
\begin{proposition}\label{prop:boundary-invariants}
Every $\Phi\in\Aut(\Om)$ extends uniquely to an invertible
complex-linear map on $M_d$ that maps $\clOm$ and
$\partial\Om$ onto themselves, respectively. Moreover, this extension
maps each of the sets
\[
\pe,\quad \pExt,\quad \pdisc,\quad
\pS,\quad \pS\setminus\pdisc
\]
onto itself.
\end{proposition}

\begin{proof}
By Theorem~\ref{thm:aut}, every $\Phi\in\Aut(\Om)$
is the restriction of a map of one of the forms
\[
T\mapsto\omega UTU^*,
\quad
T\mapsto\omega UT^{\mathsf T}U^*,
\quad \omega\in\T,\quad U\in\UU.
\]
These maps are invertible and linear, and they
preserve the numerical radius. Consequently, they map
$\clOm$ and $\partial\Om$ onto themselves. The extension
is unique because of the fact that two linear maps agreeing on the open
set $\Om$ must agree everywhere. We continue to denote the
extension by $\Phi$.

Since numerical range is invariant under unitary
similarity and transposition, both forms satisfy
\[
W(\Phi(T))=\omega W(T),
\quad T\in M_d.
\]
It follows that $\Phi(\pdisc)=\pdisc$. An invertible linear map preserving $\clOm$
maps affine complex disks in $\clOm$ to affine complex
disks in $\clOm$. Applying this observation to $\Phi$
and $\Phi^{-1}$ shows that
\[
\Phi(\pExt)=\pExt.
\]
The identification $\pe=\pExt$ from
Proposition~\ref{prop:defect} therefore gives
$\Phi(\pe)=\pe$. Since $\pS=\clpe$ and
$\Phi$ is a homeomorphism, we obtain
\[
\Phi(\pS)
=\Phi(\clpe)
=\overline{\Phi(\pe)}
=\clpe
=\pS.
\]
Finally, bijectivity and preservation of $\pdisc$ imply
\[
\Phi(\pS\setminus\pdisc)=\pS\setminus\pdisc.
\]
\end{proof}
In particular, the Shilov boundary contains distinct
automorphism orbits, distinguished already by their numerical ranges.

\begin{corollary}
\label{cor:boundary-orbits}
The automorphism group of $\Om$ acts
transitively on neither $\partial\Om$ nor $\pS$.
More precisely, $I_d$ and $2E_{12}$ belong to $\pS$
but lie in distinct automorphism orbits, and
\[
\Aut(\Om)\cdot I_d=\{\omega I_d:\omega\in\T\}.
\]
\end{corollary}

\begin{proof}
Since $\Delta_1(I_d)=0$, we have $\cD(I_d)=\{0\}$.
Thus $I_d\in\pe\subseteq\pS$ by
Theorem~\ref{thm:shilov-closure}. On the other hand,
\[
W(2E_{12})=\overline{\D},
\]
so $2E_{12}\in\pdisc\subseteq\partial_S$
by the description of the Shilov boundary in Theorem~\ref{thm:boundary}.
Again, Theorem~\ref{thm:aut} gives
\[
\Phi(I_d)=\omega I_d
\]
for every $\Phi \in \Aut(\Om)$, where $\omega$ is the scalar in $\T$ associated to $\Phi$. Hence the orbit of $I_d$ consists precisely of
the scalar unitary matrices and does not contain $2E_{12}$.
The action is therefore not transitive on $\pS$
or on $\partial\Om$.
\end{proof}
\begin{remark}
The orbit structure of $\pdisc$ depends on the size of the matrix. It is well-known that every $2\times 2$ matrix $T$ in $\pdisc$ is unitarily equivalent to the shift matrix $2E_{12}$; see e.g., \cite{Crouz, GustafsonRao}. Therefore, for $d=2$,
\[
\pdisc
=\Aut(\Om)\cdot(2E_{12}).
\]
However, for $d\ge3$, 
\[
\Aut(\Om)\cdot(2E_{12})
\subsetneq\pdisc.
\]
For example, the matrix
\[
T=2E_{12}+\tfrac12E_{33}
\]
has numerical range $\overline{\D}$ and rank two, whereas
every matrix in the orbit of $2E_{12}$ has rank one.
Consequently, $\pdisc$ contains multiple
automorphism orbits, and the numerical range, even when
specified exactly, does not determine the orbit.
\end{remark}

\subsection{Algebraic consequences}

The classification of $\Aut(\Om)$ also determines $\Aut(A(\Om))$, the set of all algebra automorphisms of $A(\Om)$. The connection is provided
by Gelfand theory: an algebra automorphism induces a
homeomorphism of the maximal ideal space, which in our setting is naturally identified with $\clOm$.

Let $P(\clOm)$ denote the space of the scalar-valued polynomials in the matrix-entry coordinates on $\clOm$. Recall that a character of $A(\Om)$ is a nonzero multiplicative linear functional
$\chi:A(\Om)\to\C$. The space of characters, denoted by
$\mathcal M(A(\Om))$, is endowed with the topology of pointwise
convergence on $A(\Om)$.

The following identification is standard for
finite-dimensional norm balls. It follows from polynomial
density, convexity of $\clOm$, and the identification of the
maximal ideal space of the uniform closure of $P(\clOm)$ with the polynomial hull of
$\clOm$; see \cite{Gamelin}. We include a direct proof for
completeness.

\begin{lemma}\label{lem:maximal-ideal-space}
The uniform closure of $P(\clOm)$ is $A(\Om)$. Moreover, the evaluation map, 
\[
\clOm\to \mathcal M(A(\Om))
\quad \text{given by} \quad
T\mapsto\delta_T,
\quad \text{where} \quad 
\delta_T(f)=f(T),
\]
for $T\in \clOm$ and $f\in A(\clOm)$, is a homeomorphism.
\end{lemma}

\begin{proof}
We first verify polynomial density. Let $f\in A(\Om)$.
For $0<r<1$, define
\[
f_r(T)=f(rT).
\]
Uniform continuity of $f$ on $\clOm$ gives
\[
\|f_r-f\|_{A(\Om)}\longrightarrow0
\quad\text{as }r\uparrow1.
\]
The function $f_r$ is holomorphic on the larger ball
$r^{-1}\Om$ which is a circular domain. So, the Taylor series of $f_r$ at zero, grouped into
homogeneous polynomials converges uniformly
on $\clOm$. Thus, $f_r$ is in the uniform closure of $P(\clOm)$, and hence so is $f$.
The reverse inclusion is immediate.

Now let $\chi\in \mathcal M(A(\Om))$. Since $\chi$ is a character
of a unital Banach algebra,
\[
\chi(1)=1,
\quad
|\chi(f)|\le\|f\|_{A(\Om)}
\quad(f\in A(\Om)).
\]
For $1\le i,j\le d$, write $z_{ij}(T):=T_{ij}$. Thus $z_{ij}\in A(\Om)$ for all $i,j$. For there to exist a $T\in \clOm$ such that $\chi(f)=f(T)$ for every $f\in A(\clOm)$, we must necessarily have $T_{ij} = \chi(z_{ij})$.
This prompts us to define
\[
T_\chi :=\bigl(\chi(z_{ij})\bigr)_{i,j=1}^d.
\]
Every complex-linear functional $\ell$ on $(M_d, \nu)$
is of the form $A\mapsto \ell(A)=\sum_{i,j=1}^d l_{ij}A_{ij}=(\sum_{i,j=1}^d l_{ij}z_{ij})(A)$ for some scalars $l_{ij}\in\mathbb C$. Consequently, 
\[
\ell(T_\chi)=\sum_{ij}l_{ij}\chi(z_{ij})=\chi\left(\sum_{ij}l_{ij}z_{ij}\right)=\chi(\ell).
\]
Here $\ell$ on the right is regarded as its restriction
to $\clOm$, which belongs to $A(\Om)$.
Let $\|\ell\|_{\nu^*}$ denote the norm of $\ell$ as a linear functional on $(M_d,\nu)$. Since $\clOm$ is the numerical radius
closed unit ball, we obtain
\[
|\ell(T_\chi)|
=|\chi(\ell)|
\le\|\ell\|_{A(\Om)}
=\|\ell\|_{\nu^*}.
\]
The dual characterization of the norm now gives
$\nu(T_\chi)\le1$, i.e., $T_\chi\in \clOm$.
 Using multiplicativity of $\chi$, we get $\chi(z_{ij}^n)=z_{ij}^n(T_{\chi})$ for any positive integer $n$, and the linearity of $\chi$ then implies
\[
\chi(p)=p(T_\chi)
\]
for every coordinate polynomial $p$. By polynomial
density in $ A(\Om)$ and continuity of $\chi$, the same identity holds for
every $f\in A(\Om)$. Hence $\chi=\delta_{T_\chi}$.

The evaluation map is therefore surjective. It is
injective because the coordinate functions separate
points, and it is continuous by the definition of the
topology on $\mathcal M(A(\Om))$. Since $\clOm$ is compact and
$\mathcal M(A(\Om))$ is Hausdorff, it is a homeomorphism.
\end{proof}
The following corollary is analogous to the classical description
of the automorphisms of the disk algebra: every algebra
automorphism is induced by composition with a conformal
automorphism of the unit disk; see \cite[p.~208]{Rochberg}.
For $A(\Om)$, Theorem~\ref{thm:aut} gives the following explicit classification of  complex algebra automorphism of $A(\Om)$. No continuity assumption on the algebra automorphism is needed.

\begin{corollary}\label{cor:algebra-aut}
A linear map $\Psi\in \Aut(A(\Om))$ if and only if 
there is a unique $\Phi\in\Aut(\Om)$ such that
\[
\Psi(f)=f\circ\Phi,\quad
f\in A(\Om).
\]
%More precisely, there exist $\omega\in\T$ and $U\in U(d)$
%such that either
%\[
%(\Psi f)(T)=f(\omega UTU^*)
%\]
%for every $f\in A(\Om)$ and $T\in K$, or
%\[
%(\Psi f)(T)=f(\omega UT^{\mathsf T}U^*)
%\]
%for every $f\in A(\Om)$ and $T\in K$.
%Conversely, each of these formulas defines a complex
%algebra automorphism of $A(\Om)$.
Every such automorphism is isometric.
\end{corollary}

\begin{proof}
Let $\Psi\in \Aut(A(\Om))$. For each $T\in \clOm$, the functional
\[
f\mapsto(\Psi f)(T)
\]
is a character of $A(\Om)$. By
Lemma~\ref{lem:maximal-ideal-space}, there is a unique
$\Phi(T)\in \clOm$ such that
\begin{align} \label{eq:Phi}
    (\Psi f)(T)=f(\Phi(T)), \quad f\in A(\Om).
\end{align}
This defines a map $\Phi:\clOm\to \clOm$. Applying the same
construction to $\Psi^{-1}$ gives its inverse.
Moreover, taking $f= z_{ij}$ in \eqref{eq:Phi} we obtain
\[
\Phi(T)=\bigl(\Psi(z_{ij})(T)\bigr)_{i,j=1}^d,
\]
where $z_{ij}$'s are the coordinate functions, that is, $z_{ij}(A)=A_{ij}$ for all $A=(A_{ij})\in M_d$.
So, $\Phi$ is continuous on $\clOm$ and holomorphic in $\Om$.
The same holds for its inverse.

We next show that $\Phi(\Om)=\Om$.
Suppose that $\Phi(T_0)\in\partial\Om$ for some
$T_0\in\Om$. By the Hahn--Banach theorem, there is
a complex-linear functional $\ell$ on $(M_d,\nu)$
such that
\[
\|\ell\|_{\nu^*}=1,
\quad
\ell(\Phi(T_0))=1.
\]
The holomorphic function $\ell\circ\Phi$ has modulus
at most one on $\Om$ and attains this bound at $T_0$.
The maximum modulus principle therefore gives
$\ell\circ\Phi\equiv1$ on $\Om$, and hence on $\clOm$
by continuity. This contradicts surjectivity of $\Phi$
on $\clOm$, since $0\in \clOm$ and $\ell(0)=0$.
Thus $\Phi(\Om)\subseteq\Om$.
Applying the same argument to $\Phi^{-1}$ yields
$\Phi(\Om)=\Om$. It follows that $\Phi|_{\Om}\in\Aut(\Om)$.
%Theorem~\ref{thm:aut} gives the asserted formulas
%on $\Om$, and continuity gives them on $K$.
Uniqueness of $\Phi$ follows because the coordinate
functions separate points.

Conversely, every element of $\operatorname{Aut}(\Om)$ as described in Theorem~\ref{thm:aut} extends
to a homeomorphism of $\clOm$, so composition with it
defines an algebra automorphism of $A(\Om)$.
Finally,
\[
\|\Psi(f)\|_{A(\Om)}
=\sup_{T\in \clOm}|f(\Phi(T))|
=\|f\|_{\clOm},
\]
which proves the isometry assertion.
\end{proof}

\section{Applications}\label{sec:application}
In this section, we determine the semialgebraic dimension of the
set of disk matrices in every matrix size. We do so by identifying
a relatively open, dense, real-analytic manifold of the same
dimension, using our approximation result
(Proposition~\ref{prop:density}) together with the local manifold theorem
of Lewis and Overton \cite[Theorem~7.4]{LO}.

Recall the set of normalized disk matrices 
\[
\pdisc=\{T\in M_d:W(T)=\overline{\D}\},
\]
and the following subset of $\pdisc$
\[
\mathcal G_d
=
\left\{
T\in\pdisc:
\begin{array}{l}
\dim\ker\Delta_\omega(T)=1
       \text{ for every }\omega\in\T,\\[2pt]
\displaystyle
\operatorname*{span}_{\omega\in\T}
\ker\Delta_\omega(T)=\C^d
\end{array}
\right\}.
\]
We also consider the cone of all disk matrices, including zero,
\[
\mathscr D_d
=
\{T\in M_d:W(T)=\nu(T)\overline{\D}\},
\]
and the subset obtained by taking positive multiples of elements
of $\mathcal G_d$:
\[
\mathscr G_d=\{rT:r>0,\ T\in\mathcal G_d\}.
\]
Applying the local theorem of Lewis and Overton
\cite[Theorem~7.4]{LO}, we show that $\mathscr G_d$ is a
real-analytic manifold relative to which the numerical radius
is partly smooth. The notion of partial smoothness was introduced by Lewis in connection with nonsmooth optimization theory \cite{LewisActive}. Roughly speaking, partial smoothness of function means that it is smooth
along a $C^2$-smooth manifold but it has sharp, nonsmooth behaviour in directions
transverse to it. The definition also requires the set of
generalized gradients to vary continuously along the manifold. For a precise definition, see \cite[Definition~2.7]{LewisActive} or \cite[Section~3]{LO}.

\begin{theorem}
\label{thm:disk-geometry}
Let $d\ge2$. Then:
\begin{enumerate}
\item[\textup{(1)}]
The set $\mathcal G_d$ is relatively open and dense in
$\pdisc$ and is a real-analytic manifold of dimension
\[
2d^2-2d-1.
\]

\item[\textup{(2)}]
The set $\mathscr G_d$ is relatively open and dense in
$\mathscr D_d$ and is a real-analytic manifold of dimension
\[
2d^2-2d.
\]
The numerical radius is real analytic on $\mathscr G_d$
and partly smooth relative to this manifold.

\item[\textup{(3)}]
In the sense of semialgebraic dimension,
\[
\dim_{\mathbb R}\pdisc=2d^2-2d-1,
\quad \text{and} \quad
\dim_{\mathbb R}\mathscr D_d=2d^2-2d.
\]
\end{enumerate}
\end{theorem}

\begin{proof}
Proposition~\ref{prop:density} yields
\[
\overline{\mathcal G}_d=\pdisc, 
\]
and so, positive scaling then shows
\[
\overline{\mathscr G}_d=\mathscr D_d.
\]
We next prove the relative openness statements. Fix $T\in\mathcal G_d$. For a self-adjoint matrix $H$, write
$\lambda_1(H)\le\cdots\le\lambda_d(H)$ for its eigenvalues, counted with multiplicity. By Weyl's perturbation theorem
\cite[Corollary~III.2.6]{Bhatia}, for any two self-adjoint matrices $H$ and $H'$,
\begin{align} \label{eq:Weyl-perturbation}
|\lambda_2(H) - \lambda_2(H') | \le \|H-H'\|.  
\end{align}
Therefore, for $\omega, \omega'\in \T$,
\begin{align*}
    |\lambda_2(\Delta_\omega(T)) - \lambda_2(\Delta_{\omega'}(T)) | \le \|\Delta_\omega(T) - \Delta_{\omega'}(T)\| \le |\omega - \omega'|\|T\|.
\end{align*}
This proves the continuity of the map $\omega \mapsto \lambda_2(\Delta_\omega(T))$ from $\T$ to $\mathbb{R}_{\ge 0}$. Since $\dim \operatorname{ker} \Delta_\omega(T) =1$, $\lambda_2(\Delta_\omega(T)) >0$. Thus, by the continuity of the map above on the compact set $\T$ we obtain 
\[
\delta:= \min_{\omega\in\T} \lambda_2\bigl(\Delta_\omega(T)\bigr)>0.
\]
Again, for any $\omega \in \T$ and $T' \in M_d$, the estimation \eqref{eq:Weyl-perturbation} along with $\|\Delta_\omega(T) - \Delta_\omega(T')\| \le \|T-T'\|$ imply that 
\[
\lambda_2\bigl(\Delta_\omega(T')\bigr)
\ge
\lambda_2\bigl(\Delta_\omega(T)\bigr)
-\|\Delta_\omega(T')-\Delta_\omega(T)\|
\ge \delta-\|T'-T\|.
\]
Thus, if $T'\in\pdisc$ and $\|T'-T\|<\delta/2$,
then
\[
\lambda_2\bigl(\Delta_\omega(T')\bigr)>\delta/2
\quad(\omega\in\T).
\]
Since $T'\in\pdisc$, every $\Delta_\omega(T')$
is positive semidefinite and singular. Its kernel
therefore remains one-dimensional.
Choose $\omega_1,\ldots,\omega_d\in\T$ and unit vectors
\[
x_j\in\ker\Delta_{\omega_j}(T)
\quad(1\le j\le d)
\]
that form a basis of $\C^d$. Since $\Delta_{\omega_j}(T)$ restricted to $(\ker \Delta_{\omega_j}(T))^\perp$ is injective, there exists $S_j \in M_d$ such that $S_j \Delta_{\omega_j}(T) =P_{(\ker \Delta_{\omega_j}(T))^\perp}$, the orthogonal projection onto $(\ker \Delta_{\omega_j}(T))^\perp$.

We now show that the corresponding kernel lines vary continuously near the matrix $T$, i.e., we may choose
unit vectors
\[
x_j(T')\in\ker\Delta_{\omega_j}(T')
\]
converging to $x_j$ as $T'\to T$ with $T'\in \pdisc$. 
For that purpose, let 
$$0< \epsilon < \min \left \lbrace \min_{1\le j \le d} \frac{1}{\|S_j\|}, \delta/2 \right \rbrace,$$ and let $T' \in \pdisc$ with $\|T-T'\|< \epsilon$. Fix $1\le j \le d$. Choose a unit vector $v_j$ in $\operatorname{ker} \Delta_{\omega_j}(T')$. Then we can write 
\(v_j=\lambda_j x_j+y\) for some $\lambda_j \in\C$ and $y\in(\operatorname{ker}\Delta_{\omega_j}(T))^\perp$. It follows that 
\begin{equation}\label{eq:norm-y-estimate}
    \|v_j -\lambda_j x_j\|=\|y\|. 
\end{equation}
 Then
\begin{align*}
   \|y\|\leq\|S_j\Delta_{\omega_j}(T) y\| \leq \|S_j\|\|\Delta_{\omega_j}(T) y\|=\|S_j\|\|(\Delta_{\omega_j}(T) - \Delta_{\omega_j}(T'))v_j\|<\|S_j\|\epsilon. 
\end{align*}
Thus, using \eqref{eq:norm-y-estimate} we get
\[
\|v_j -\lambda_j x_j \|<\|S_j\|\epsilon < 1.
\] 
So, we must have $\lambda_j\neq 0$. Consequently, with $e^{i\theta_j} = \frac{|\lambda_j|}{\bar{\lambda}_j}$
\[
\|e^{i\theta_j} v_j - x_j\|\leq \|\lambda_j x_j -e^{-i\theta_j} x_j\|+\|v_j-\lambda_j x_j \|=|1-|\lambda_j||+\|v_j -\lambda_j x_j\|\leq 2\|v_j-\lambda_j x_j\| <\|S_j\|\epsilon.
\]
This shows that the unit vector,
$$
x_j(T') := e^{i\theta_j} v_j \in \operatorname{ker} \Delta_{\omega_j}(T') 
$$
is such that $\| x_j - x_j(T')\| < \|S_j\|\epsilon$ whenever $T'\in \pdisc$ with $\|T-T'\|< \epsilon$. As $\epsilon$ can be chosen to be arbitrarily small, $x_j(T') \to x_j$ whenever $T' \to T$ with $T'\in \pdisc$ for each $1\le j \le d$.

Moreover, the linear independence of $\{x_1(T'),\dots, x_d(T')\}$ persists for $T'$ sufficiently close to
$T$ as 
\[
\det[ x_1(T')\ x_2(T')\ \cdots\ x_d(T')]\to \det[x_1\ x_2\ \cdots\ x_d]\neq 0.
\]
Thus, we can find a suitable operator-norm open ball $\mathcal{B}_T$ around $T$ such that 
$$
\mathcal{B}_T \cap \pdisc \subset \mathcal G_d,
$$
proving that $\mathcal G_d$ is relatively open in $\pdisc$. 
Again, the normalization map
\[
X\longmapsto \frac{X}{\nu(X)}
\]
is continuous on $M_d\setminus\{0\}$ and
\[
\mathscr G_d
=
\left\{
X\in\mathscr D_d\setminus\{0\}:
\frac{X}{\nu(X)}\in\mathcal G_d
\right\}. 
\]
So, from the relative openness of $\mathcal G_d$ in $\pdisc$, it follows that $\mathscr G_d$ is relatively open in $\mathscr D_d$.

We now verify the hypotheses of Lewis-Overton's local
manifold theorems \cite[Theorem~6.4]{LO} and \cite[Theorem~7.4]{LO}.
 Fix $T\in\mathcal G_d$
and choose a outer factorization of $\Delta_\omega(T)$,
\[
\Delta_\omega(T)
=(A+\omega B)^*(A+\omega B).
\]
Since $\operatorname{rank} \Delta_\omega(T)=d-1$ for $\omega \in \T$ and
$T \in \pdisc$, the outer factor has exactly
$d-1$ rows. Thus, $A,B\in M_{d-1,d}(\C)$, and
\[
\operatorname{rank}(A+\omega B)=d-1
\quad(\omega\in\T).
\]

For $1\le j\le d$, let $F_j(z)$ denote the square
matrix obtained by deleting the $j$th column of
$A+zB$. Define
\[
p(z)=
\begin{pmatrix}
\det F_1(z)\\
-\det F_2(z)\\
\vdots\\
(-1)^{d-1}\det F_d(z)
\end{pmatrix}.
\]
The cofactor identity gives
\[
(A+zB)p(z)=0
\quad(z\in\C).
\]
Each component of $p$ has degree at most $d-1$.
Moreover, full row rank on $\T$ ensures that
$p(\omega)\ne0$ for every $\omega\in\T$. Hence
\[
\ker\Delta_\omega(T)=\C p(\omega)
\quad(\omega\in\T).
\]

Write
\[
p(z)=v_0+zv_1+\cdots+z^{d-1}v_{d-1},
\quad \text{for } v_0,\ldots,v_{d-1}\in\C^d.
\]
Since
\[
\operatorname{span}\{p(\omega):\omega\in\T\}=\C^d
\]
and every $p(\omega)$ belongs to
$\operatorname{span}\{v_0,\ldots,v_{d-1}\}$,
the coefficient vectors $v_0,\ldots,v_{d-1}$
form a basis of $\C^d$.
Set
\[
G=[v_{d-1}\ \ v_{d-2}\ \ \cdots\ \ v_0],
\quad
f(w)=
\begin{pmatrix}
\omega\\ \omega^2\\ \vdots\\ \omega^d
\end{pmatrix}.
\]
Then $G\in M_d$ is invertible, and, for $w\in\T$,
\[
Gf(\omega)=\omega^dp(\omega^{-1}),
\quad
\operatorname{Re}(\bar\omega T) Gf(\omega)=(I-\Delta_{\omega^{-1}}(T))Gf(\omega)=Gf(\omega).
\]
The largest eigenvalue of
$\operatorname{Re}(\bar \omega T)$ is one and is
simple, because
$\dim\ker\Delta_{\bar \omega}(T)=1$.
Thus $T$ satisfies precisely the hypotheses of
\cite[Theorem~6.4]{LO}. Positive multiples of $T$
satisfy the hypotheses of \cite[Theorem~7.4]{LO},
with the largest eigenvalue scaled accordingly. Then by \cite[Theorem~6.4]{LO}, $\pdisc$ is locally a
real-analytic manifold of codimension $2d+1$ around
each point of $\mathcal G_d$. Relative openness
therefore makes $\mathcal G_d$ a real-analytic
manifold of dimension
\[
2d^2-2d-1.
\]
Likewise, \cite[Theorem~7.4]{LO} shows that
$\mathscr D_d$ is locally a real-analytic manifold
of codimension $2d$ around each point of
$\mathscr G_d$. The same theorem states that the
numerical radius is real analytic on this local
manifold and partly smooth relative to it.
Relative openness transfers these conclusions to
$\mathscr G_d$, which has dimension
\[
2d^2-2d.
\]

Finally, all four sets are semialgebraic by the
Tarski--Seidenberg theorem \cite[Theorem~2.2.1]{BCR}. Indeed, their defining
conditions can be expressed by polynomial equalities
and inequalities with quantifiers over unit vectors
and the unit circle. Since taking closure does not
change semialgebraic dimension, the density identities
give
\[
\dim_{\mathbb R}\pdisc
=\dim_{\mathbb R}\mathcal G_d=2d^2-2d-1
\]
and
\[
\dim_{\mathbb R}\mathscr D_d
=\dim_{\mathbb R}\mathscr G_d=2d^2-2d.
\]
\end{proof}

We end with the following remark.
\begin{remark}
Lewis and Overton obtained the dimension formula as in the theorem above for $3\times3$
matrices \cite[Corollary~9.9]{LO}.  We have extended their result for any $d\ge2$.
\end{remark}

\vspace{0.1in} 

\noindent\textbf{Acknowledgement:} The first named author is supported by Prime Minister's Research Fellowship, ID: 1303115. The research of the second author is supported by ANRF-NPDF (PDF/2025/002836). The third and fourth named author's research is supported by the Anusandhan National Research Foundation (ANRF), Government of India, under the Mathematical Research Impact-Centric Support (MATRICS) scheme Grant No. ANRF/ARGM/2025/002455/MTR and ANRF/ARGM/2025/000573/MTR, respectively.

\vspace{0.1in}
\noindent\textbf{Data Availability:}
No datasets were generated or analyzed during the current study. 

\vspace{0.1in}
\noindent\textbf{Conflict of interest:} There is no conflict of interest.

\vspace{0.1in}
\noindent\textbf{AI Disclosure:} This research was motivated by the authors' recent work and carried out under their direction. The authors acknowledge the use of large language models (LLMs) as assistive tools to explore proof strategies, survey the relevant literature, identify several examples, and develop an application. The manuscript was written entirely in the authors' own words. The authors accept full responsibility for the correctness of the mathematical arguments, the accuracy of the references, and the content of the final text.

\end{document}